\documentclass[a4paper,leqno]{amsart}
\usepackage[margin=30truemm]{geometry}
\usepackage{fancyhdr,appendix,graphicx,layout}
\usepackage{amsmath,amsthm,amssymb}
\usepackage[shortlabels]{enumitem}
\setlist[enumerate]{font=\normalfont}
\usepackage{physics}

\usepackage[numbers]{natbib}
\usepackage{bbm}
\usepackage{bm}
\usepackage{tikz}
\usepackage{tikz-cd}
\usetikzlibrary{positioning,arrows.meta,decorations.markings,calc}
\tikzset{
    cells={font=\everymath\expandafter{\the\everymath\displaystyle}},
}
\usepackage{caption}
\usepackage[pagewise]{lineno}

\usepackage[normalem]{ulem}
\usepackage{float}

\usepackage{color}
\definecolor{darkgreen}{rgb}{0,0.7,0}

\definecolor{darkblue}{rgb}{0,0,0.7} 
\newcommand{\defn}[1]{\textsl{\color{darkblue} #1}}

\usepackage[hyperpageref]{backref}
\usepackage[pagebackref]{hyperref}
\hypersetup{
    colorlinks=true,
    linkcolor=red,  
    filecolor=blue,  
    urlcolor=orange, 
    citecolor=violet   
}
\renewcommand*{\backref}[1]{}  
   \renewcommand*{\backrefalt}[4]{
      \ifcase #1 
         Not cited.
      \or
         Cited on page #2.
      \else
         Cited on pages #2.
      \fi}

\usepackage{cleveref}

\makeatletter
\newcommand\ReDeclareMathOperator[2]{%
    \begingroup \escapechar\m@ne\xdef\@gtempa{{\string#1}}\endgroup
    \expandafter\@ifundefined\@gtempa
        {\@latex@error{Command \string#1 undefined}\@ehc}
        \relax
    \let\@ifdefinable\@rc@ifdefinable
    \DeclareMathOperator#1{#2}}
\makeatother

\counterwithin{equation}{subsection}  
\crefname{thm}{Theorem}{Theorems}
\crefname{dfn}{Definition}{Definitions}
\crefname{dfnprop}{Definition-Proposition}{Definition-Proposition}
\crefname{prop}{Proposition}{Propositions}
\crefname{lem}{Lemma}{Lemmas}
\crefname{cor}{Corollary}{Corollaries}
\crefname{clm}{Claim}{Claims}
\crefname{ass}{Assumption}{Assumption}
\crefname{cond}{Condition}{Condition}
\crefname{nota}{Notation}{Notation}
\crefname{conj}{Conjecture}{Conjecture}
\crefname{fct}{Fact}{Facts}
\crefname{rmk}{Remark}{Remarks}
\crefname{eg}{Example}{Examples}
\crefname{que}{Question}{Questions}
\crefname{figure}{Figure}{Figures}
\crefname{table}{Table}{Tables}
\crefname{section}{Section}{Sections}
\crefname{subsection}{Subsection}{Subsections}
\crefname{appendix}{Appendix}{Appendices}
\crefname{equation}{}{}
\crefname{main}{Theorem}{Theorems}

\theoremstyle{plain}
\newtheorem{thm}{Theorem}[section]

\newtheorem{lem}[thm]{Lemma}
\newtheorem{cor}[thm]{Corollary}

\theoremstyle{definition}
\newtheorem{dfn}[thm]{Definition}

\newtheorem{eg}[thm]{Example}
\newtheorem{que}[thm]{Question}

\theoremstyle{remark}
\newtheorem{rmk}[thm]{Remark}

\newcommand{\D}{\mathcal D}

\newcommand{\ZZ}{\mathbb{Z}}

\DeclareMathOperator{\rad}{rad}
\ReDeclareMathOperator{\top}{top}

\DeclareMathOperator{\id}{id}

\DeclareMathOperator{\proj}{proj}

\let\mod\relax
\DeclareMathOperator{\mod}{mod}

\DeclareMathOperator{\per}{per}

\DeclareMathOperator{\Hom}{Hom}
\DeclareMathOperator{\End}{End}
\DeclareMathOperator{\Aut}{Aut}

\DeclareMathOperator{\Ext}{Ext}

\ReDeclareMathOperator{\l}{\ell}

\renewcommand{\leq}{\leqslant}
\renewcommand{\le}{\leqslant}

\title[Arrow counts under derived equivalence]{How defining relations control arrow counts under derived equivalence}
\author{Bohan Xing}
\date{\today}
\hypersetup{pdftitle={How defining relations control arrow counts under derived equivalence},pdfauthor={Bohan Xing}}

\newcommand{\Addresses}{{%
  \bigskip
  \footnotesize
  B. Xing, \textsc{School of Mathematical Sciences, Laboratory of Mathematics and Complex Systems, Beijing Normal University, Beijing 100875, P.R. China}\par\nopagebreak
  \textit{E-mail address}: \texttt{bhxing@mail.bnu.edu.cn}
}}

\begin{document}

\begin{abstract}
Recently, Briggs and Rubio y Degrassi proved that (semi)monomial algebras which are derived equivalent have the same number of arrows in their Gabriel quivers. When the number of arrows does change, what determines the size of the change? For a class of bound quiver algebras, we show that the difference in arrow counts is the difference between the ranks of two graphs constructed from the coefficient matrices of the defining relations. These matrices also give a criterion for recognizing when such an algebra admits a monomial presentation. For skew-gentle algebras, we also show that derived equivalence preserves the numbers of ordinary arrows and special loops. Finally, we realize every integer as the difference in arrow counts between two derived equivalent algebras.
\end{abstract}

\maketitle

\section{Introduction}

There is a basic question in representation theory as to which numerical invariants are preserved under derived equivalence. For example, the number of isomorphism classes of simple modules is one such invariant, since their classes form a basis of the Grothendieck group of the bounded derived category \cite[Chapter III]{Happel88}. Thus derived equivalent bound quiver algebras have the same number of vertices in their Gabriel quivers. For monomial algebras, and more generally for semimonomial algebras, Briggs and Rubio y Degrassi proved that the number of arrows is also preserved \cite[Theorem~5.5]{BDR}. Their theorem further shows that if a split algebra is derived equivalent to a semimonomial algebra, then its Gabriel quiver has at least as many arrows. This leads naturally to the following question.

\begin{que}\label{que:arrow-counts}
How large can the difference in the numbers of arrows in the Gabriel quivers of two derived equivalent algebras be? What data associated with such algebras can determine the difference?
\end{que}

We illustrate Question~\ref{que:arrow-counts} with the following example.

\begin{eg}
The Brenner--Butler tilting modules described in \cite[Section~3.1]{AGM02} give the four derived equivalences in Figure~\ref{fig:intro-arrow-counts}. The quivers on the left are related by reflections at the leaves $3$ and $6$, so all the algebras in the figure are derived equivalent.

\begin{figure}[htbp]
\centering
\begingroup
\newcommand{\introvertices}[1]{%
  \foreach \vertex/\xx/\yy in {#1}{\node (q\vertex) at (\xx,\yy) {$\vertex$};}}
\newcommand{\introquiver}[2]{%
  \begin{tikzpicture}[baseline=(current bounding box.center),x=0.86cm,y=0.77cm,
      every node/.style={inner sep=1.6pt},>=stealth]
    #1
    \foreach \tail/\head in {#2}{\draw[->] (q\tail) -- (q\head);}
  \end{tikzpicture}}
\newcommand{\introtreenodes}{\introvertices{1/0/.87,2/0/0,3/0/-.87,4/1.14/0,5/2.44/0,6/3.55/.68,7/3.55/-.68}}
\setlength{\tabcolsep}{4pt}
\begin{tabular}{@{}c c c c c@{}}
 & Path algebra & & Tilted algebra & Arrow counts \\[4pt]
(a) &
\introquiver{\introtreenodes}{1/4,2/4,3/4,4/5,5/6,5/7} &
$\xrightarrow{\text{tilt at }5}$ &
\introquiver{\introvertices{1/0/.86,2/0/0,3/0/-.86,4/1.62/0,5/1.62/.93,6/3.32/.60,7/3.32/-.60}}{1/4,2/4,3/4,5/4,4/6,4/7} &
$6\to6$ \\
 & & & $[546]=[547]=0$ & \\[9pt]
(b) &
\introquiver{\introtreenodes}{1/4,2/4,3/4,4/5,6/5,5/7} &
$\xrightarrow{\text{tilt at }5}$ &
\introquiver{\introvertices{1/0/.87,2/0/0,3/0/-.87,4/1.19/0,5/2.38/.87,6/3.57/0,7/2.38/-.87}}{1/4,2/4,3/4,5/4,5/6,4/7,6/7} &
$6\to7$ \\
 & & & $[547]=[567]$ & \\[9pt]
(c) &
\introquiver{\introtreenodes}{1/4,2/4,3/4,4/5,6/5,5/7} &
$\xrightarrow{\text{tilt at }4}$ &
\introquiver{\introvertices{4/0/0,1/1.18/.87,2/1.18/0,3/1.18/-.87,5/2.44/0,6/3.55/.68,7/3.55/-.68}}{4/1,4/2,4/3,1/5,2/5,3/5,6/5,5/7} &
$6\to8$ \\
 & & & $[415]+[425]+[435]=0$ & \\[9pt]
(d) &
\introquiver{\introtreenodes}{1/4,2/4,4/3,4/5,6/5,5/7} &
$\xrightarrow{\text{tilt at }4}$ &
\introquiver{\introvertices{4/0/0,1/1.18/.98,2/1.18/-.98,3/1.18/0,5/2.44/0,6/3.55/.68,7/3.55/-.68}}{4/1,4/2,1/3,2/3,1/5,2/5,6/5,5/7} &
$6\to8$ \\
 & & & $[413]=[423],\quad [415]=[425]$ &
\end{tabular}
\endgroup
\caption{Arrow counts in a single derived equivalence class. Here $[ijk]$ denotes the path $i\to j\to k$.}
\label{fig:intro-arrow-counts}
\end{figure}
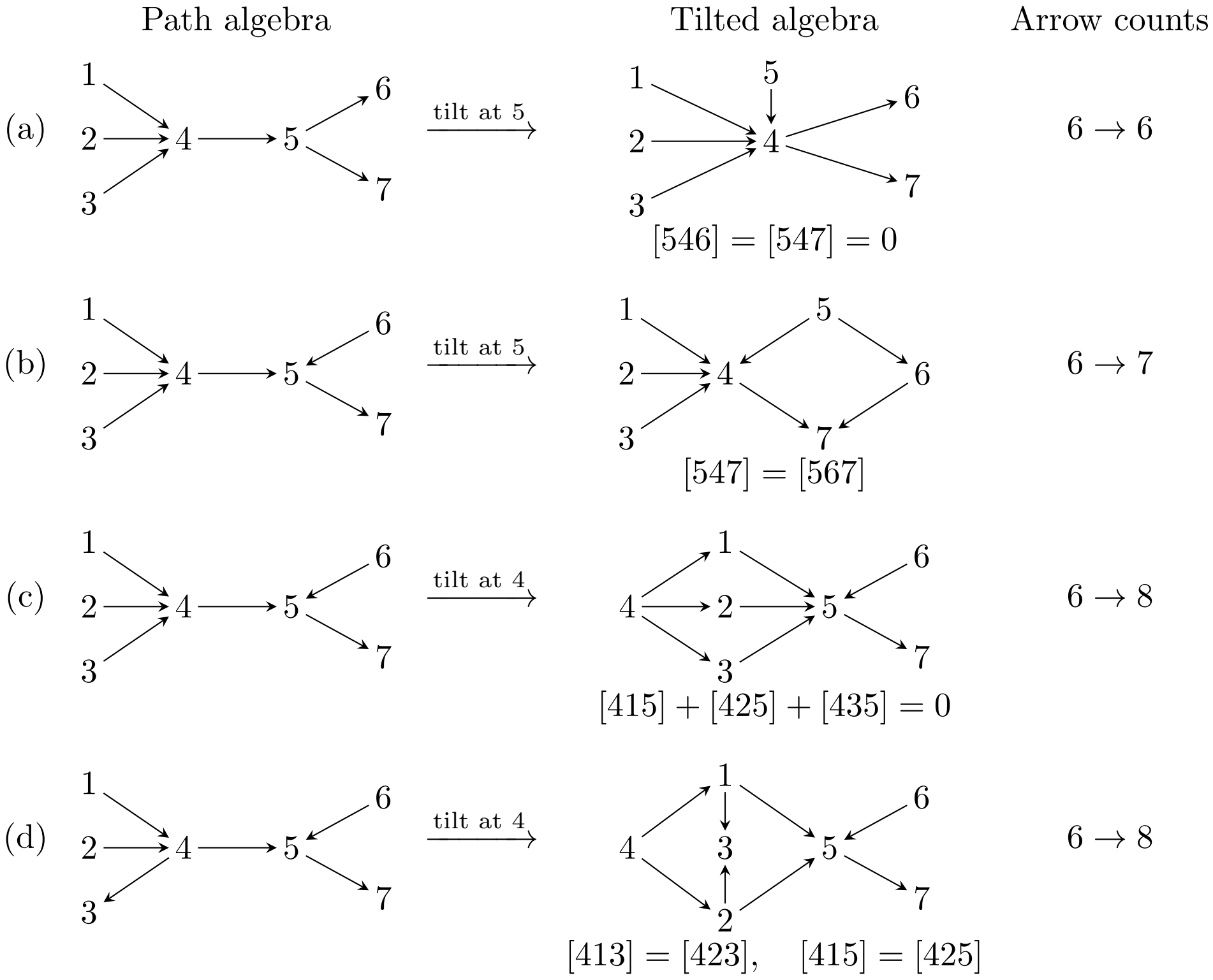

In (a), the tilted algebra has two monomial relations and the number of arrows stays the same. In (b), it has one commutativity relation and one additional arrow. In (c) and (d), the number of arrows increases by two, with a single three-term relation in (c) and two commutativity relations in (d).
\end{eg}

The preceding example suggests that the change in arrow count under derived equivalence depends on how paths occur together in the defining relations. This naturally leads us to ask the question in the title.

\begin{que}
How do defining relations control arrow counts under derived equivalence?
\end{que}

In this paper we give conditions under which the defining relations determine the change in arrow count observed in Figure~\ref{fig:intro-arrow-counts}. The first difficulty is that a change of basis in an arrow space can also change the defining relations while preserving the Gabriel quiver. For example, let
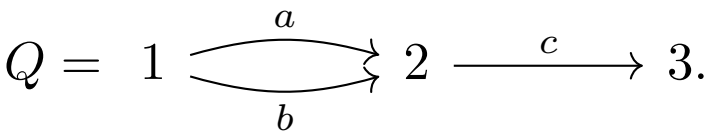
\[
Q=\begin{tikzcd}[column sep=large]
1 \arrow[r,bend left=16,"a"] \arrow[r,bend right=16,"b"'] & 2 \arrow[r,"c"] & 3 .
\end{tikzcd}
\]
Then we have
\[
\Bbbk Q/\langle ac\rangle \cong \Bbbk Q/\langle ac-bc\rangle.
\]
Thus, the same algebra admits both a monomial presentation and a presentation with the commutativity relation on the same quiver. In Example~\ref{eg:rowwise-disjoint}, a monomial algebra even admits a presentation in which the two paths in each binomial relation have no arrow in common. We therefore begin by asking when a given set of defining relations allows one to recognize whether the algebra it defines is monomial.

\begin{dfn}\label{def:intro-presentations}
We consider admissible presentations $A=\Bbbk Q/I$ of the following form. The ideal $I$ has a set of generators consisting of paths and uniform relations $\rho_1,\ldots,\rho_r$. Let $I_{\rm mon}$ be the ideal generated by the chosen path generators, so that
\[
I=I_{\rm mon}+\langle\rho_1,\ldots,\rho_r\rangle.
\]
After omitting from each $\rho_\ell$ the terms belonging to $I_{\rm mon}$, we call the distinct paths occurring with nonzero coefficient in the $\rho_\ell$ the \defn{distinguished paths}. We require that
\begin{enumerate}
\item the arrows admit positive integral degrees for which all distinguished paths have the same degree, and
\item any two distinct distinguished paths with the same source and target have different first arrows and different last arrows.
\end{enumerate}
If the distinguished paths are $q_1,\ldots,q_N$, the \defn{coefficient matrix} is the matrix $C=(c_{\ell j})$ determined by $\rho_\ell=\sum_{j=1}^N c_{\ell j}q_j$.
\end{dfn}

For such a presentation, Theorem~\ref{thm:recognition} shows that $A$ is monomial if and only if $C$ has full column rank. Examples include canonical algebras \cite{Ringel90} and, more generally, toupie algebras \cite{ALS}. The criterion also applies to skew-gentle algebras \cite{GP99} and, more generally, to clannish algebras \cite{CBClans} with idempotent special loops, as in \cite[Definition~2.2]{Hansper22}.

For a coefficient matrix $C$, we write $\Gamma_C$ for its relation graph and $\operatorname{rk}(\Gamma_C)$ for the rank of this graph, as in Definition~\ref{def:relation-graph}.

\begin{thm}[{see Corollaries~\ref{cor:derived-arrow-count} and~\ref{cor:skew-separate-counts}}]
Let $A$ and $B$ be connected split basic algebras that are derived equivalent over $\Bbbk$.
\begin{enumerate}
\item Suppose that $A$ and $B$ admit presentations as in Definition~\ref{def:intro-presentations}, with coefficient matrices $C_A$ and $C_B$, respectively. If, in each presentation, no two distinct distinguished paths share an arrow and each distinguished path contains at least two distinct arrows, then
\[
|Q_1^A|-|Q_1^B|
=\operatorname{rk}(\Gamma_{C_A})-\operatorname{rk}(\Gamma_{C_B}).
\]
\item Suppose that $A$ and $B$ are skew-gentle and that the ordinary quiver of each defining triple has at least three vertices. Then the two triples have the same number of ordinary arrows and the same number of special loops.
\end{enumerate}
\end{thm}

As an application of (1) in the above theorem, we give an answer to the first part of Question~\ref{que:arrow-counts}.

\begin{cor}[{see Corollary~\ref{cor:arbitrary-arrow-difference}}]
For every integer $d$, there exist two derived equivalent $\Bbbk$-algebras $A$ and $B$ such that
\[
    |Q_1^A|-|Q_1^B|=d.
\]
Moreover, we can choose $A$ and $B$ to be nonmonomial algebras, each defined by a single minimal quadratic relation.
\end{cor}

\medskip
\noindent
\textbf{Outline.}
In Section~\ref{sec:2}, we recall some preliminaries on quiver algebras, derived equivalences and automorphism groups.
In Section~\ref{sec:presentations}, we give a criterion for monomial algebras in terms of the coefficient matrices of their defining relations. As an application, we characterize when a skew-gentle algebra is monomial.
In Section~\ref{sec:arrows}, we study the difference between the numbers of arrows in the Gabriel quivers of two derived equivalent algebras by using relation graphs. In particular, we study the numbers of ordinary arrows and special loops of skew-gentle algebras under derived equivalences.

\medskip
\noindent
\textbf{Conventions and notation.}
Throughout this paper, $\Bbbk$ is a field. All algebras are finite-dimensional over $\Bbbk$ and all modules are finite-dimensional right modules. For each path $p$ in a quiver $Q$, we denote by $s(p)$, $t(p)$ and $\ell(p)$ its source, target and length, respectively. We write paths from left to right and compose morphisms from right to left. Thus $e_i(\Bbbk Q)e_j$ is spanned by the paths from $i$ to $j$, where $e_i$ and $e_j$ are the corresponding vertex idempotents.

For a path $p$, we define its \defn{content} to be
\[
    \nu(p)=(\nu_a(p))_{a\in Q_1}\in\ZZ^{Q_1},
\]
where $\nu_a(p)$ denotes the number of occurrences of the arrow $a$ in $p$.

A \defn{$\ZZ$-grading} on an algebra $A$ is a decomposition $A=\bigoplus_{d\in\ZZ}A_d$ into $\Bbbk$-subspaces such that $A_{d_1}A_{d_2}\subseteq A_{d_1+d_2}$ for all $d_1,d_2\in\ZZ$. We call $A_d$ the homogeneous component of degree $d$. A nonzero element $x\in A_d$ is \defn{homogeneous} of degree $d$, and we write $\deg x=d$. When we assign an integer degree to each arrow of $Q$, we get a grading on $\Bbbk Q$ in which each vertex idempotent has degree zero and the degree of a path is the sum of the degrees of its arrows.

\medskip
\noindent
\textbf{Use of AI.} While I was working on an earlier paper, GPT-6.0 Astra provided a proof of \cite[Lemma~3.1]{CX-almost-gentle}. At the time, I realized that the argument could be adapted to positively graded presentations. This observation prompted me to return to the present project and led to my proof of Lemma~\ref{lem:graded-presentation}. GPT-6.2 Astra provided draft proofs of Theorems~\ref{thm:arrow-count} and~\ref{thm:skew-arrow-count} and Corollary~\ref{cor:skew-separate-counts}. I checked and revised these arguments. I also used GPT-6.2 Astra to edit the English in the manuscript. I take full responsibility for the content of this paper.

\medskip
\noindent
\textbf{Acknowledgments.} I thank Lleonard Rubio y Degrassi for his talk at ICRA~21 in Shanghai, where he presented his work \cite{BDR}. When I mentioned after the talk the pattern I had noticed in some nonmonomial examples, he reminded me that a monomial algebra can also admit a presentation with a commutativity relation. Our discussion led me to consider the presentations in Definition~\ref{def:intro-presentations} at an early stage of this project. I also thank Pengyun Chen for several stimulating discussions.


\section{Preliminaries}\label{sec:2}

\subsection{Bound quivers and derived equivalence}
Let $R$ be the arrow ideal of $\Bbbk Q$. An ideal $I$ is \defn{admissible} if $R^m\subseteq I\subseteq R^2$ for some $m\geq2$. For $A=\Bbbk Q/I$ with $I$ admissible, the Jacobson radical is $\rad A=R/I$. We identify the vertex subalgebra $\Bbbk Q_0=\bigoplus_{i\in Q_0}\Bbbk e_i$ with its image in $A$. Write $\bar p$ for the image in $A$ of a path $p$. Then the images of the arrows $i\to j$ form a basis of $e_i\bigl(\rad A/(\rad A)^2\bigr)e_j$. Therefore, $Q$ is the Gabriel quiver of $A$, and $|Q_1|=\dim_{\Bbbk}\bigl(\rad A/(\rad A)^2\bigr)$. When the algebra needs to be specified, we write $Q^A$ for its Gabriel quiver, with vertex set $Q_0^A$ and arrow set $Q_1^A$.

We recall three notions of relation for a bound quiver $(Q,I)$.

\begin{enumerate}[(i)]
\item (see \cite[Section~1]{BDR}) An element of $I$ is called a \defn{relation}. Write a nonzero relation as $\rho=\sum_{j=1}^m\lambda_jp_j$, where the $p_j$ are distinct paths and $\lambda_j\in\Bbbk^\times$. We call $\rho$ \defn{uniform} if all the $p_j$ have the same source and the same target.

\item (see \cite[Section~1]{BDR}) The relation $\rho$ is a \defn{minimal relation} if $\sum_{j\in J}\lambda_jp_j\notin I$ for every nonempty proper subset $J\subsetneq\{1,\ldots,m\}$. Such a relation is uniform, since otherwise one of its nonzero components $e_i\rho e_{i'}$ would be a proper subsum belonging to $I$.

\item (cf.\ \cite[Section~1.1]{Bongartz83}) We call a set $\mathcal R$ of uniform generators of $I$ a \defn{minimal set of defining relations} if the residue classes $(\rho+(RI+IR))_{\rho\in\mathcal R}$ form a $\Bbbk$-basis of $I/(RI+IR)$.
\end{enumerate}

\begin{lem}\label{lem:minimal-defining-relations}
Let $\mathcal R$ be a finite set of uniform generators of $I$. Suppose that $Q$ has no oriented cycles, or that the arrows of $Q$ can be assigned positive integral degrees for which every element of $\mathcal R$ is homogeneous. Then the following statements are equivalent.
\begin{enumerate}
\item No proper subset of $\mathcal R$ generates $I$ as a two-sided ideal.
\item The residue classes of the elements of $\mathcal R$ form a $\Bbbk$-basis of $I/(RI+IR)$.
\end{enumerate}
 Under either hypothesis, $I$ admits a minimal set of defining relations whose elements are all minimal relations.
\end{lem}

\begin{proof}
The equivalence in the acyclic case is due to Bongartz \cite[Section~1.2]{Bongartz83}. We only prove it in the graded case.

\smallskip
\noindent\(\underline{(1)\Rightarrow(2)}\).
Since $\mathcal R$ is a set of uniform generators of $I$, the residue classes of the elements in $\mathcal R$ span $I/(RI+IR)$. Choose a subset $\mathcal S\subseteq\mathcal R$ whose residue classes form a basis of $I/(RI+IR)$. Then we have $I=\langle\mathcal S\rangle+RI+IR.$
Let $M:=I/\langle\mathcal S\rangle$. Note that $M$ is a graded $\Bbbk Q$-bimodule satisfying $M=RM+MR$. Suppose that $M\neq 0$ and let $d=\min\{n\mid M_n\neq 0\}$. Since the degrees of the arrows are positive, we have $0\neq M_d=(RM+MR)_d=0$, which is a contradiction. Thus $M=0$, that is, $I=\langle\mathcal S\rangle$. By (1), we have $\mathcal S=\mathcal R$.

\smallskip
\noindent\(\underline{(2)\Rightarrow(1)}\). Clear.

\smallskip
For the last assertion, if a relation $\rho\in\mathcal R$ is not minimal, then there exists a nonempty proper subsum $\sigma$ of $\rho$ such that $\sigma\in I$. We replace $\rho$ by the two relations $\sigma$ and $\rho-\sigma$. Note that both relations are uniform (and homogeneous in the graded case). Repeating this process, we obtain a finite set $\mathcal R'$ of minimal relations generating $I$. Choose a subset $\mathcal T\subseteq\mathcal R'$ which generates $I$ and is minimal with respect to inclusion. By the above equivalence, $\mathcal T$ is a minimal set of defining relations of $I$.
\end{proof}

\begin{rmk}
A generating set of minimal relations may contain redundant elements. Under either hypothesis of Lemma~\ref{lem:minimal-defining-relations}, any finite such set contains a minimal set of defining relations. Indeed, a subset of smallest cardinality that still generates $I$ satisfies condition~(1) of the lemma.
\end{rmk}

\begin{rmk}
The two conditions in Lemma~\ref{lem:minimal-defining-relations} can be different. For instance, let $\Bbbk Q=\Bbbk[x]$ and $I=\langle x^2\rangle$. The elements $x^2-x^3$ and $x^3$ generate $I$, but neither element generates $I$ on its own. However, $RI+IR=\langle x^3\rangle$, so the class of $x^3$ in $I/(RI+IR)$ is zero. Note that the relation $x^3$ is itself minimal in the sense of \cite[Section~1]{BDR}, since it consists of a single term.
\end{rmk}

For each vertex $i$, let $P_i=e_iA$ and $S_i=P_i/e_i(\rad A)$ be the corresponding indecomposable projective and simple right modules. Since $\Hom_A(P_j,P_i)\cong e_iAe_j$, a path from $i$ to $j$ induces a map $P_j\to P_i$ by left multiplication. Under this identification, path multiplication agrees with composition.

If $\mathcal R$ is a minimal set of defining relations, the number of its elements from $i$ to $j$ is
\[
 \dim_{\Bbbk}e_i\bigl(I/(RI+IR)\bigr)e_j=\dim_{\Bbbk}\Ext_A^2(S_i,S_j).
\]
Indeed, the classes of those relations form a basis of the space on the left by uniformity. The equality of dimensions is due to Bongartz \cite[Section~1.1, Corollary]{Bongartz83}. In particular, the number of minimal defining relations is determined by the algebra.

Write $\D^b(A)=\D^b(\mod A)$ for the bounded derived category of finitely generated right $A$-modules and $\per A=K^b(\proj A)$ for its full subcategory of perfect complexes. Two algebras $A$ and $B$ are \defn{derived equivalent} if there is a $\Bbbk$-linear triangle equivalence $\D^b(A)\simeq\D^b(B)$. Such an equivalence preserves the number of simple modules, since their classes form a basis of $K_0(\D^b(A))$.

\subsection{Monomial presentations and automorphisms}

We recall the definition of a monomial algebra (see, for example, \cite{HZ91}) and, more generally, that of a semimonomial algebra (see \cite[Section~1]{GAS} and \cite[Definition~1.6]{BDR}).

\begin{dfn}
An algebra is \defn{monomial} if it admits an admissible presentation $\Bbbk Q/I$ with $I$ generated by paths. It is \defn{semimonomial} if it admits an admissible presentation $\Bbbk Q/I$ in which, for every minimal relation $\rho\in I$ and every arrow $a\in Q_1$, the number of occurrences of $a$ is the same in all paths appearing with nonzero coefficient in $\rho$.
\end{dfn}

Thus, for a monomial presentation, the residue classes of the paths outside $I$ form a basis of $\Bbbk Q/I$. 

\begin{thm}[{\cite[Theorem~5.5]{BDR}}]
Let $\Bbbk$ be a field, and let $A$ and $B$ be derived equivalent finite-dimensional $\Bbbk$-algebras. If $A$ is split and $B$ is semimonomial, then the Gabriel quiver of $A$ has at least as many arrows as that of $B$. In particular, if both algebras are semimonomial, then their Gabriel quivers have the same number of arrows.
\end{thm}

For the remainder of this subsection, suppose that $\Bbbk$ is algebraically closed. 

Write $\Aut^\circ_{\Bbbk Q_0}(A)$ for the identity component of the group of $\Bbbk$-algebra automorphisms of $A$ that fix each vertex idempotent $e_i$. Write $\operatorname{Out}(A)=\Aut_{\Bbbk}(A)/\operatorname{Inn}(A)$ for the outer automorphism group of $A$ and $\operatorname{Out}^\circ(A)$ for its identity component.

We recall the following facts.
\begin{itemize}
\item For a connected linear algebraic group $H$, write $\operatorname{rk}H$ for the dimension of a maximal torus of $H$. Any two maximal tori of $H$ are conjugate \cite{Milne}.

\item Guil-Asensio and Saor\'in characterize semimonomial algebras using $\operatorname{rk}\Aut^\circ_{\Bbbk}(A)$ \cite[Theorem~1.2]{GAS}.

\item If $A$ and $B$ are derived equivalent, then $\operatorname{Out}^\circ(A)$ and $\operatorname{Out}^\circ(B)$ are isomorphic as algebraic groups \cite[Theorem~17]{HZS}. In particular, they have the same rank.
\end{itemize}

\begin{lem}\label{lem:outer-rank}
One has $\operatorname{rk}\Aut^\circ_{\Bbbk Q_0}(A)\leq |Q_1|$. If $Q$ is connected, then
\[
 \operatorname{rk}\operatorname{Out}^\circ(A)
     =\operatorname{rk}\Aut^\circ_{\Bbbk Q_0}(A)-|Q_0|+1.
\]
\end{lem}

\begin{proof}
Let $T$ be a torus of $\Aut^\circ_{\Bbbk Q_0}(A)$. Since $\Bbbk$ is algebraically closed, there is a basis of $\rad A$ consisting of common eigenvectors of $T$ (see \cite[Theorem~12.12]{Milne}). From this basis, we can choose elements $x_1,\ldots,x_m$ whose images form a basis of $\rad A/(\rad A)^2$. Note that $m=|Q_1|$ and that $x_1,\ldots,x_m$ together with the vertex idempotents generate $A$.

If $t\in T$ acts trivially on $\rad A/(\rad A)^2$, then $t(x_j)=x_j$ for all $j=1,\ldots,m$. Since $t$ also fixes the vertex idempotents, we have $t=\id_A$. Thus $T$ acts faithfully on $\rad A/(\rad A)^2$, and its image with respect to the above basis is contained in $(\Bbbk^\times)^m$. Therefore, by taking $T$ to be a maximal torus, we have
\[
    \operatorname{rk}\Aut^\circ_{\Bbbk Q_0}(A)
    =\dim T\leq m=|Q_1|.
\]

Now suppose that $Q$ is connected. Let $q\colon\Aut_{\Bbbk}(A)\to\operatorname{Out}(A)$ be the canonical projection. Since $q(\Aut^\circ_{\Bbbk}(A))=\operatorname{Out}^\circ(A)$, we consider the morphism
\[
    \pi\colon
    \Aut^\circ_{\Bbbk Q_0}(A)
    \hookrightarrow\Aut^\circ_{\Bbbk}(A)
    \overset{q}{\twoheadrightarrow}\operatorname{Out}^\circ(A).
\]
We first show that $\pi$ is surjective.

Since $A/\rad A\cong\prod_{i\in Q_0}\Bbbk$, by the connectedness of $\Aut^\circ_{\Bbbk}(A)$, for each $g\in\Aut^\circ_{\Bbbk}(A)$ we have
\[
    g(e_i)\equiv e_i\pmod{\rad A}
    \qquad\text{for all }i\in Q_0.
\]
Set $u_g=\sum_{i\in Q_0}g(e_i)e_i$. Note that $u_g\in 1+\rad A$ and $u_ge_i=g(e_i)e_i=g(e_i)u_g$. Thus the automorphism $h_g$ given by $h_g(x)=u_g^{-1}g(x)u_g$ fixes all the vertex idempotents and satisfies $q(h_g)=q(g)$.
It is easy to check that $g\mapsto h_g$ is a morphism. Since $h_{\id_A}=\id_A$, by connectedness we have $h_g\in\Aut^\circ_{\Bbbk Q_0}(A)$. This shows that $\pi$ is surjective.

For each $d=\sum_{i\in Q_0}c_i e_i$ with $c_i\in\Bbbk^\times$, denote by $\operatorname{Ad}_d$ the inner automorphism given by $x\mapsto dxd^{-1}$.
These automorphisms form a torus $D$ in $\ker\pi$. For each arrow $a\colon i\to j$, we have $\operatorname{Ad}_d(\bar a)=c_ic_j^{-1}\bar a$. Since $Q$ is connected, $\operatorname{Ad}_d=\id_A$ if and only if all the $c_i$ are equal. Thus $\dim D=|Q_0|-1$.

Let $T$ be a maximal torus of $\Aut^\circ_{\Bbbk Q_0}(A)$ containing $D$. We will show that $\ker(\pi|_T)=D$. For each $t\in\ker(\pi|_T)$, write $t=\operatorname{Ad}_u$ with $u\in A^\times$. Let $d=\sum_{i\in Q_0}c_i e_i$ such that $u\equiv d\pmod{\rad A}$.
For each $x\in\rad A$, we have
\[
    uxu^{-1}\equiv dxd^{-1}\pmod{(\rad A)^2}.
\]
Since both $t$ and $\operatorname{Ad}_d$ belong to $T$ and $T$ acts faithfully on $\rad A/(\rad A)^2$, we have $t=\operatorname{Ad}_d\in D$. Thus $\ker(\pi|_T)=D$.
By the surjectivity of $\pi$ and \cite[Proposition~17.20]{Milne}, $\pi(T)$ is a maximal torus of $\operatorname{Out}^\circ(A)$. Therefore,
\[
    \operatorname{rk}\operatorname{Out}^\circ(A)=\dim\pi(T)=\dim T-\dim D=\operatorname{rk}\Aut^\circ_{\Bbbk Q_0}(A)-|Q_0|+1.
\]
\end{proof}

For connected $Q$, Lemma~\ref{lem:outer-rank} gives $\operatorname{rk}\operatorname{Out}^\circ(A)\leq |Q_1|-|Q_0|+1$ (cf.~\cite[Theorem~5.1]{BDR} for the same upper bound on the maximal toral rank of $\mathrm{HH}^1(A)$).

The next lemma allows us to choose a monomial presentation compatible with a given grading on $A$ and to compare the two presentations at the level of path algebras.

\begin{lem}\label{lem:graded-presentation}
Suppose that the arrows of $Q$ have positive integral degrees and that $I$ is homogeneous for the resulting grading. If $A=\Bbbk Q/I$ is monomial, then there exist a quiver $Q'$ with $Q'_0=Q_0$ and positive integral degrees on its arrows, an admissible monomial ideal $M$ of $\Bbbk Q'$, and a graded $\Bbbk Q_0$-algebra isomorphism $F\colon\Bbbk Q'\to\Bbbk Q$ such that $F(M)=I$.
\end{lem}

\begin{proof}
Let $\varphi\colon\Bbbk Q'/M\to A$ be an isomorphism, where $M$ is an admissible monomial ideal of $\Bbbk Q'$. By relabelling the vertices and conjugating by a unit of $A$ (as in the proof of Lemma~\ref{lem:outer-rank}), we may assume that $Q'_0=Q_0$ and $\varphi(e_i)=e_i$ for all $i\in Q_0$.

Following the proof of \cite[Lemma~3.1]{CX-almost-gentle}, we consider the torus $T$ of $\Aut^\circ_{\Bbbk Q_0}(A)$ given by scaling the images of the arrows of $Q'$ independently. Since $\dim T=|Q'_1|=|Q_1|$, by Lemma~\ref{lem:outer-rank}, $T$ is a maximal torus of $\Aut^\circ_{\Bbbk Q_0}(A)$.

For each $\lambda\in\Bbbk^\times$, define an automorphism $h_\lambda$ of $A$ by $h_\lambda(x)=\lambda^d x$, for each $x\in A_d$. Denote by $H$ the image of the morphism
\[
    \Bbbk^\times\longrightarrow\Aut_{\Bbbk Q_0}(A),
    \qquad \lambda\longmapsto h_\lambda.
\]
Then $H$ is a torus of $\Aut^\circ_{\Bbbk Q_0}(A)$. By the conjugacy of maximal tori, there exists $g\in\Aut^\circ_{\Bbbk Q_0}(A)$ such that $H\subseteq gTg^{-1}$. Replacing $\varphi$ by $g\circ\varphi$, we may assume that $H\subseteq T$ (where $T$ is the torus corresponding to the new presentation).

For each arrow $b\in Q'_1$, the subspace $\Bbbk\varphi(\bar b)$ is $T$-stable and hence $H$-stable. Note that the weight spaces of $H$ on $A$ are precisely the homogeneous components of $A$. Thus $\varphi(\bar b)$ is homogeneous. Since $ \rad A=\bigoplus_{d>0}A_d$, we have $\deg\varphi(\bar b)>0$. We define a positive integral grading on $\Bbbk Q'$ by setting
$\deg b:=\deg\varphi(\bar b)$ for all $b\in Q'_1$.

Now we construct a graded $\Bbbk Q_0$-algebra homomorphism $F\colon\Bbbk Q'\to\Bbbk Q$ as follows. For each $b\in Q'_1$, choose a homogeneous element $F(b)\in e_{s(b)}(\Bbbk Q)e_{t(b)}$ such that $F(b)+I=\varphi(\bar b)$.
Write $F(b)=L(b)+h(b)$, where $L(b)$ is a linear combination of arrows and $h(b)$ is a linear combination of paths f length at least two.
Since $\varphi$ induces an isomorphism
\[
    \rad(\Bbbk Q'/M)/(\rad(\Bbbk Q'/M))^2
    \xrightarrow{\sim}\rad A/(\rad A)^2,
\]
the map
\[
    L\colon\Bbbk Q'_1\longrightarrow\Bbbk Q_1,
    \qquad b\longmapsto L(b),
\]
is an isomorphism of graded $\Bbbk Q_0$-bimodules. Thus $L$ induces a graded $\Bbbk Q_0$-algebra isomorphism from $\Bbbk Q'$ to $\Bbbk Q$, which we also denote by $L$.

Consider the graded endomorphism $G:=L^{-1}\circ F$ of $\Bbbk Q'$. For each arrow $b\in Q'_1$, we have $G(b)=b+L^{-1}(h(b))$. Consequently, for each path $p$ in $Q'$, we have
\[
    G(p)=p+\sum_{\substack{\deg q=\deg p\\
                         \ell(q)>\ell(p)}}c_q q,
    \qquad c_q\in\Bbbk.
\]
Since the degrees of the arrows are positive, for each $d\geq 0$, there are only finitely many paths of degree $d$. Ordering these paths by their lengths, we obtain a triangular matrix of $G|_{(\Bbbk Q')_d}$ with all diagonal entries equal to $1$. Therefore, $G$ is an isomorphism, and so is $F$.

Let $\pi\colon\Bbbk Q\to A$ and $\pi'\colon\Bbbk Q'\to\Bbbk Q'/M$ be the canonical projections. By the construction of $F$, we have $\pi\circ F=\varphi\circ\pi'$. Thus $F^{-1}(I)=M$, and hence $F(M)=I$.
\end{proof}

\section{A rank criterion for monomial presentations}\label{sec:presentations}

Let $A=\Bbbk Q/I$ with $I$ an admissible ideal of $\Bbbk Q$. In this section, we give a criterion for $A$ to be monomial in terms of its defining relations.

\subsection{The coefficient matrix}

\begin{dfn}\label{setup:paths}
Suppose that $I=I_{\rm mon}+\langle\rho_1,\ldots,\rho_r\rangle$, where $I_{\rm mon}$ is an ideal generated by paths and the $\rho_\ell$ are uniform relations. Without loss of generality, we assume that none of the paths appearing in the $\rho_\ell$ belongs to $I_{\rm mon}$.

Denote by $q_1,\ldots,q_N$ the distinct paths appearing with nonzero coefficients in the $\rho_\ell$. We call them the \defn{distinguished paths}. Write
\[
    \rho_\ell=\sum_{j=1}^N c_{\ell j}q_j,
    \qquad \ell=1,\ldots,r.
\]
We call $C=(c_{\ell j})\in\Bbbk^{r\times N}$ the \defn{coefficient matrix} of the relations $\rho_1,\ldots,\rho_r$.
\end{dfn}

Note that $\ell(q_j)\geq 2$ for all $j=1,\ldots,N$ since $I$ is admissible. If $I=I_{\rm mon}$, we may take $N=0$ and $C$ to be the empty matrix.

\begin{lem}\label{lem:common-degree-relations}
With the notations as above, suppose that the arrows of $Q$ can be assigned positive integral degrees such that all the distinguished paths have the same degree $d$.
Let $W=\operatorname{span}_{\Bbbk}\{\rho_1,\ldots,\rho_r\}$. Then we have
\begin{equation}\label{eq:degree-d-relations}
    I_d=(I_{\rm mon})_d\oplus W,\qquad
    I\cap\operatorname{span}_{\Bbbk}\{q_1,\ldots,q_N\}=W.
\end{equation}
\end{lem}

\begin{proof}
The ideal $\langle\rho_1,\ldots,\rho_r\rangle$ is spanned over $\Bbbk$ by the nonzero products $u\rho_\ell v$, where $u$ and $v$ are paths, possibly of length zero. Such a product has degree $\deg u+d+\deg v$. Since every arrow has positive degree, the product has degree $d$ only when both $u$ and $v$ are trivial. In that case $u\rho_\ell v=\rho_\ell$. Thus the degree-$d$ part of $\langle\rho_1,\ldots,\rho_r\rangle$ is $W$, and hence $I_d=(I_{\rm mon})_d+W$.

Since $I_{\rm mon}$ is generated by paths, it has a $\Bbbk$-basis consisting of the paths that contain one of its generators as a subpath. None of $q_1,\ldots,q_N$ belongs to this basis. By linear independence of the paths in $\Bbbk Q$, we have
\[
   I_{\rm mon}\cap\operatorname{span}_{\Bbbk}\{q_1,\ldots,q_N\}=0.
\]
Since each $q_j$ has degree $d$, we have
\[
   I\cap\operatorname{span}_{\Bbbk}\{q_1,\ldots,q_N\}
   = I_d\cap\operatorname{span}_{\Bbbk}\{q_1,\ldots,q_N\}
   = W.
\]
The last equality follows from $I_d=(I_{\rm mon})_d\oplus W$.
\end{proof}

\begin{thm}\label{thm:recognition}
Let $Q$ be a finite quiver, let $I$ be an admissible ideal of $\Bbbk Q$, and put $A=\Bbbk Q/I$. Write $I=I_{\rm mon}+\langle\rho_1,\ldots,\rho_r\rangle$ as in Definition~\ref{setup:paths}, with distinguished paths $q_1,\ldots,q_N$ and coefficient matrix $C$.

Assume that the arrows of $Q$ can be assigned positive integral degrees so that all $q_j$ have the same degree. Moreover, suppose that for each pair of vertices $i,j$, the distinguished paths from $i$ to $j$ have pairwise distinct first arrows and pairwise distinct last arrows. Then the following conditions are equivalent.
\begin{enumerate}
\item $A$ admits a monomial presentation.
\item $I=I_{\rm mon}+\langle q_1,\ldots,q_N\rangle$.
\item $\operatorname{rank} C=N$.
\end{enumerate}
\end{thm}

\begin{proof}
\noindent\underline{$(3)\Rightarrow(2)\Rightarrow(1)$}. When $C$ has full column rank, every $q_j$ is a linear combination of the $\rho_\ell$. Thus $I$ has the path generators in (2), which give a monomial presentation of $A$.

\noindent\underline{$(1)\Rightarrow(3)$}. Suppose that $A$ is monomial and $\operatorname{rank} C<N$. Let $\overline{\Bbbk}$ be an algebraic closure of $\Bbbk$. A monomial presentation of $A$ gives a monomial presentation of $A\otimes_{\Bbbk}\overline{\Bbbk}$ with the same quiver and the same path relations. Since $C$ also has the same rank over both fields, we may assume that $\Bbbk$ is algebraically closed.

Let $d$ be the common degree of the distinguished paths. By Lemma~\ref{lem:common-degree-relations}, $I\cap\operatorname{span}_{\Bbbk}\{q_1,\ldots,q_N\}=W$ has dimension $\operatorname{rank} C<N$. We may therefore choose a distinguished path $q$ with $q\notin I$.

By Lemma~\ref{lem:graded-presentation}, there is a graded $\Bbbk Q_0$-algebra isomorphism $F\colon\Bbbk Q'\to\Bbbk Q$ taking an admissible monomial ideal $M$ onto $I$. Let $\rho_\ell$ be a relation in which $q$ occurs. Since $M$ is monomial, $F^{-1}(\rho_\ell)$ is a linear combination of paths in $M_d$. Applying $F$ shows that $q$ occurs in $F(w)$ for at least one of these paths $w$.

Since $M$ is admissible, we can write $w=w_1w_2$ with both factors of positive length. Let $p_1$ and $p_2$ be paths occurring in $F(w_1)$ and $F(w_2)$, respectively. Since $F$ is graded, the initial segment $p_1$ has degree $\deg w_1$. Positivity of the arrow degrees implies that a path has at most one initial segment of this degree. Thus $p_1p_2$ occurs in $F(w_1)F(w_2)=F(w)$ with coefficient equal to the product of the two coefficients. In particular, we may write $q=uv$, where $u$ occurs in $F(w_1)$ with coefficient $\alpha\ne0$ and $v$ occurs in $F(w_2)$ with coefficient $\beta\ne0$.

Every path in $uF(w_2)$ or $F(w_1)v$ therefore occurs in $F(w)$ and has the same endpoints as $q$. In $uF(w_2)$ it also has the same first arrow as $q$, and in $F(w_1)v$ it has the same last arrow as $q$. By hypothesis, $q$ is the only distinguished path in either product. Since $F(w)\in I_d$, equation~\eqref{eq:degree-d-relations} places every other path in these products in $I_{\rm mon}$. Hence
\[
   uF(w_2)+I=\beta(q+I),
   \qquad
   F(w_1)v+I=\alpha(q+I).
\]

Since $F^{-1}(q)\notin M$, we may choose a path $z\notin M$ occurring in $F^{-1}(q)$ with nonzero coefficient. The paths outside $M$ form a basis of $\Bbbk Q'/M$. Applying $F^{-1}$ to the two equalities above therefore shows that $z$ occurs in both $F^{-1}(u)w_2$ and $w_1F^{-1}(v)$. Thus $z$ begins with $w_1$ and ends with $w_2$. Since $\deg z=d=\deg w_1+\deg w_2$ and all arrows have positive degree, we obtain $z=w_1w_2=w\in M$, a contradiction.
\end{proof}

The hypotheses of Theorem~\ref{thm:recognition} hold whenever the distinguished paths are pairwise \defn{arrow-disjoint}, that is, no two share an arrow. Indeed, if $d$ is a common multiple of their lengths, we may give every arrow on $q_j$ degree $d/\ell(q_j)$ and all other arrows degree one. In the standard presentation of a toupie algebra, the paths occurring in the nonmonomial defining relations are branches from the source to the sink, and distinct branches share no arrow. Thus the criterion applies to toupie algebras, including canonical algebras \cite[Section~2.2]{ALS}.

\begin{eg}\label{eg:three-arms}
Let $Q$ be the quiver
\[
\begin{tikzcd}[row sep=1.1em,column sep=2.4em]
  & 2 \arrow[dr,"b_1"] & \\
  1 \arrow[ur,"a_1"] \arrow[r,"a_2"] \arrow[dr,"a_3"'] & 3 \arrow[r,"b_2"] & 5 \\
  & 4 \arrow[ur,"b_3"'] &
\end{tikzcd}.
\]
Let $q_j=a_jb_j$ for $1\leq j\leq3$ and $I=\langle q_1+q_2,q_2+q_3\rangle$. The coefficient matrix is
\[
 C=\begin{pmatrix}1&1&0\\0&1&1\end{pmatrix}.
\]
Since $C$ has rank two over every field and has three columns, $\Bbbk Q/I$ is nonmonomial by Theorem~\ref{thm:recognition}.
\end{eg}

\begin{eg}\label{eg:rowwise-disjoint}
Let $Q$ be the quiver
\[
\begin{tikzcd}[column sep=3em]
  1 \arrow[r,bend left=18,"a"] \arrow[r,bend right=18,"b"'] & 2 \arrow[r,bend left=18,"c"] \arrow[r,bend right=18,"d"'] & 3
\end{tikzcd}
\]
and let $I$ be generated by $\rho_1=ac+bd$ and $\rho_2=ad+bc$. The two paths in each relation are arrow-disjoint, but $ac$ and $ad$ share $a$. Assume that $\operatorname{char}\Bbbk\ne2$. The pairs $a+b,a-b$ and $c+d,c-d$ are bases of the two arrow spaces, and
\[
 (a+b)(c+d)=\rho_1+\rho_2,\qquad
 (a-b)(c-d)=\rho_1-\rho_2.
\]
Thus $\Bbbk Q/I$ is monomial. Here (1) holds and (3) fails, since $\operatorname{rank} C=2<4$. Thus the equivalence in Theorem~\ref{thm:recognition} can fail if the condition on first and last arrows is imposed only within each relation.
\end{eg}

\subsection{Skew-gentle algebras}

Let $Q$ be a finite quiver and let $Z$ be a set of paths of length two in $Q$. Recall that $(Q,Z)$ is a \defn{gentle pair} if the ideal $\langle Z\rangle$ is admissible and the following conditions hold \cite{AS87} (see also \cite[Section~3]{BH07}).
\begin{enumerate}
\item At most two arrows start at each vertex, and at most two arrows end at each vertex.
\item For each arrow $a$, there is at most one arrow $b$ with $s(b)=t(a)$ for which $ab\in Z$, and at most one for which $ab\notin Z$.
\item For each arrow $a$, there is at most one arrow $c$ with $t(c)=s(a)$ for which $ca\in Z$, and at most one for which $ca\notin Z$.
\end{enumerate}
The algebra $\Bbbk Q/\langle Z\rangle$ associated to a gentle pair is called \defn{gentle}.

Let $(Q,Z)$ be a gentle pair and let $\mathrm{Sp}\subseteq Q_0$. Write $Q^{\mathrm{sp}}$ for the quiver obtained from $Q$ by adjoining a loop $\varepsilon_v$ at each $v\in\mathrm{Sp}$. The triple $(Q,Z,\mathrm{Sp})$ is \defn{skew-gentle} if $(Q^{\mathrm{sp}},Z\cup\{\varepsilon_v^2\mid v\in\mathrm{Sp}\})$ is a gentle pair \cite{GP99, BH07}. Its associated \defn{skew-gentle algebra} is
\[
   A=\Bbbk Q^{\mathrm{sp}}\big/\big\langle Z\cup
   \{\varepsilon_v^2-\varepsilon_v\mid v\in\mathrm{Sp}\}\big\rangle .
\]
We call the vertices in $\mathrm{Sp}$ \defn{special} and the arrows of $Q$ \defn{ordinary}.

Write $Q^{\mathrm{sg}}$ for the Gabriel quiver of $A$. We use the following admissible presentation of $A$ \cite[Section~2.1]{LSV}.
\begin{enumerate}
\item Each vertex $i\notin\mathrm{Sp}$ has a single lift to $Q^{\mathrm{sg}}$, denoted by $i$. Each vertex $i\in\mathrm{Sp}$ has two lifts, denoted by $i^+$ and $i^-$.

\item For each arrow $a\colon i\to j$ in $Q$ and each choice of lifts $x$ of $i$ and $y$ of $j$, there is an arrow $a_{x,y}\colon x\to y$ in $Q^{\mathrm{sg}}$. These are all the arrows of $Q^{\mathrm{sg}}$.

\item For each $ab\in Z$, put $v=t(a)=s(b)$. For each lift $x$ of $s(a)$ and each lift $y$ of $t(b)$, we impose the zero relation $a_{x,v}b_{v,y}=0$ if $v\notin\mathrm{Sp}$. If $v\in\mathrm{Sp}$, we impose the commutativity relation
\begin{equation}\label{eq:split-binomial}
   a_{x,v^+}b_{v^+,y}-a_{x,v^-}b_{v^-,y}=0.
\end{equation}
\end{enumerate}

At a special vertex $v$, the gentle conditions on $Q^{\mathrm{sp}}$ allow at most one incoming and one outgoing ordinary arrow. If both $a\colon i\to v$ and $b\colon v\to j$ exist, then $a\varepsilon_v$ is permitted, so $ab\in Z$. Theorem~\ref{thm:recognition} now gives the following criterion.

\begin{cor}\label{cor:skew-monomial}
A finite-dimensional skew-gentle algebra is monomial if and only if no special vertex has both an incoming and an outgoing ordinary arrow.
\end{cor}

\begin{proof}
For fixed endpoints, each path in \eqref{eq:split-binomial} is determined by its first arrow and also by its last arrow, and the $r$ binomial relations involve $2r$ distinct paths of length two, so Theorem~\ref{thm:recognition} shows that $A$ is monomial if and only if $r=0$, as claimed.
\end{proof}

\begin{eg}\label{eg:a3-special-loop}
Let $Q$ be the quiver of type $A_3$ with orientation $1\xrightarrow{a}2\xrightarrow{b}3$.

For the triple $(Q,\varnothing,\{1\})$, the only defining relation before splitting is $\varepsilon_1^2=\varepsilon_1$. Splitting vertex $1$ gives
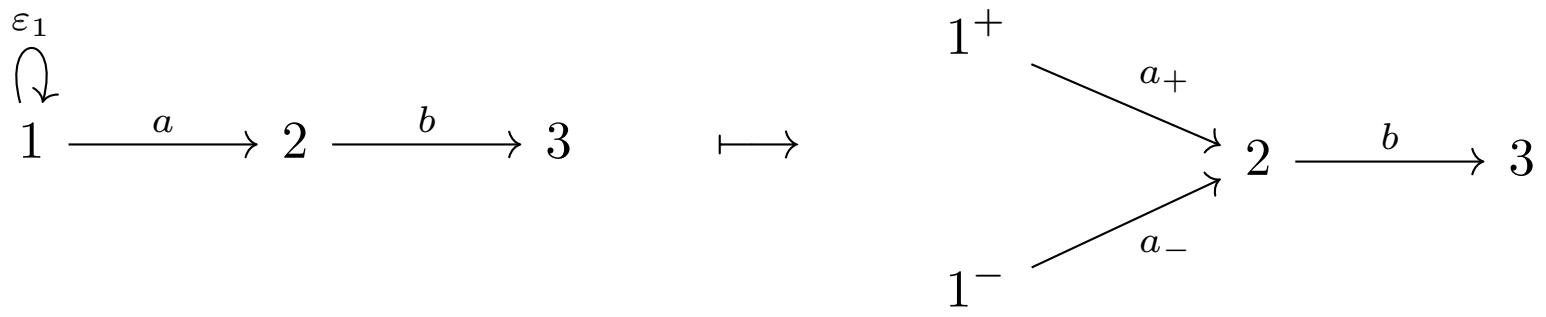
\[
\begin{tikzcd}[column sep=large]
  1 \arrow[loop above,"\varepsilon_1"] \arrow[r,"a"] & 2 \arrow[r,"b"] & 3
\end{tikzcd}
\qquad\longmapsto\qquad
\begin{tikzcd}[row sep=small,column sep=large]
  1^+ \arrow[dr,"a_+"] && \\
  & 2 \arrow[r,"b"] & 3 \\
  1^- \arrow[ur,"a_-"'] &&
\end{tikzcd}
\]
with no defining relations. Thus the algebra is the hereditary path algebra of type $D_4$.

For the triple $(Q,\{ab\},\{2\})$, the defining relations before splitting are $\varepsilon_2^2=\varepsilon_2$ and $ab=0$. Splitting vertex $2$ gives
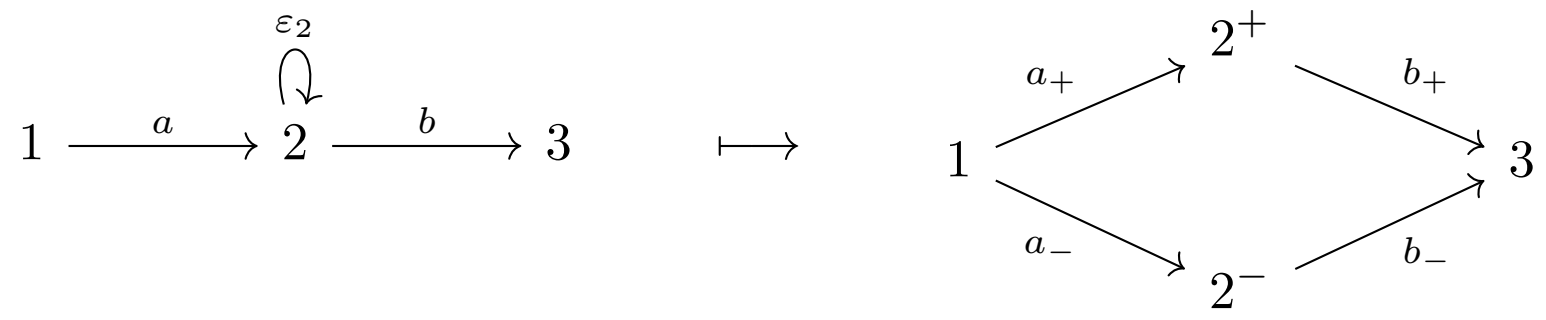
\[
\begin{tikzcd}[column sep=large]
  1 \arrow[r,"a"] & 2 \arrow[loop above,"\varepsilon_2"] \arrow[r,"b"] & 3
\end{tikzcd}
\qquad\longmapsto\qquad
\begin{tikzcd}[row sep=small,column sep=large]
  & 2^+ \arrow[dr,"b_+"] & \\
  1 \arrow[ur,"a_+"] \arrow[dr,"a_-"'] && 3 \\
  & 2^- \arrow[ur,"b_-"'] &
\end{tikzcd}
\]
with the single relation $a_+b_+=a_-b_-$. Its coefficient matrix $C=(1,-1)$ has rank one and two columns, so the commutative diamond admits no monomial presentation by Theorem~\ref{thm:recognition}.
\end{eg}

\begin{rmk}
Skew-gentle algebras form a special class of the clannish algebras introduced by Crawley-Boevey \cite{CBClans} (see also \cite{BTCB}). More generally, a finite-dimensional clannish algebra whose special-loop polynomials split over $\Bbbk$ admits a presentation satisfying the hypotheses of Theorem~\ref{thm:recognition}. The same rank criterion therefore determines whether it is monomial.
\end{rmk}

\begin{rmk}
Briggs and Rubio y Degrassi proved \cite[Theorem~5.6]{BDR} that each derived equivalence class of finite-dimensional $\Bbbk$-algebras contains only finitely many monomial algebras up to isomorphism. The same conclusion holds for skew-gentle algebras. Indeed, let $n$ be the number of isomorphism classes of simple modules, which is preserved by derived equivalence. For a skew-gentle triple $(Q,Z,\mathrm{Sp})$ defining an algebra in this class, we have $|Q_0|+|\mathrm{Sp}|=n$ and $|Q_1|\leq 2|Q_0|$. Thus there are only finitely many choices for $Q$ up to isomorphism. For each $Q$, the sets $\mathrm{Sp}$ and $Z$ are chosen from the vertices and the paths of length two, respectively, so only finitely many triples occur.
\end{rmk}

\section{Relation matrices and arrow counts under derived equivalence}\label{sec:arrows}

Throughout this section the algebras are connected and split basic. We express the difference in arrow counts in terms of the defining relations, first for arrow-disjoint paths and then for skew-gentle algebras. The final application realizes every integer as the arrow difference for two algebras each defined by a single relation. 

\subsection{The row space and the contents of the paths}

For an admissible presentation $A=\Bbbk Q/I$ over an algebraically closed field, put
\[
 \delta(A)=|Q_1|-\operatorname{rk}\Aut^\circ_{\Bbbk Q_0}(A)
          =|Q_1|-|Q_0|+1-\operatorname{rk}\operatorname{Out}^{\circ}(A),
\]
where the second equality follows from Lemma~\ref{lem:outer-rank}. The number $|Q_0|$ is the rank of $K_0(\D^b(A))$, and $\operatorname{Out}^{\circ}(A)$ is invariant under derived equivalence \cite[Theorem~17]{HZS}. Hence for derived equivalent $A$ and $B$,
\begin{equation}\label{eq:derived-difference}
 |Q_1^A|-|Q_1^B|=\delta(A)-\delta(B).
\end{equation}

We now associate a graph to the coefficient matrix $C$.

\begin{dfn}\label{def:relation-graph}
Let $C$ be a matrix over $\Bbbk$ with $N$ columns. We put $C$ in reduced row echelon form by elementary row operations. The \defn{relation graph} $\Gamma_C$ has vertices $1,\ldots,N$. In each nonzero row, we join the column of the leading $1$ to every other column with a nonzero entry in that row. The \defn{rank} of $\Gamma_C$ is
\[
   \operatorname{rk}(\Gamma_C)=N-\#\{\text{connected components of }\Gamma_C\}.
\]
Each isolated vertex counts as one component. Equivalently, $\operatorname{rk}(\Gamma_C)$ is the number of edges in a spanning forest of $\Gamma_C$. In particular, the empty graph has rank zero.

If the columns of $C$ correspond to paths $q_1,\ldots,q_N$ in $Q$, let $\Delta_C$ be the integer matrix with one row $\nu(q_i)-\nu(q_j)$ for each edge $\{i,j\}$ of $\Gamma_C$, where $i<j$.
\end{dfn}

\begin{eg}
For the three paths $q_1,q_2,q_3$ in Example~\ref{eg:three-arms}, the coefficient matrix $C$ and its reduced row echelon form are
\[
   C=\begin{pmatrix}1&1&0\\0&1&1\end{pmatrix}
   \qquad\text{and}\qquad
   \begin{pmatrix}1&0&-1\\0&1&1\end{pmatrix},
\]
respectively. The first row joins column $1$ to column $3$, and the second joins column $2$ to column $3$. Thus
\[
   \Gamma_C\colon\qquad
   \begin{tikzcd}[column sep=2em]
      1 \arrow[r,dash] & 3 \arrow[r,dash] & 2
   \end{tikzcd}
\]
is connected, so $\operatorname{rk}(\Gamma_C)=3-1=2$. The edges $\{1,3\}$ and $\{2,3\}$ give the rows $\nu(q_1)-\nu(q_3)$ and $\nu(q_2)-\nu(q_3)$, respectively. Since $q_j=a_jb_j$, ordering the columns by $a_1,b_1,a_2,b_2,a_3,b_3$ gives
\[
   \Delta_C=
   \begin{pmatrix}
      1&1&0&0&-1&-1\\
      0&0&1&1&-1&-1
   \end{pmatrix}.
\]
\end{eg}

\begin{thm}\label{thm:arrow-count}
Let $\Bbbk$ be algebraically closed. Suppose $A$ has a presentation as in Definition~\ref{setup:paths} in which the distinguished paths have a common degree for some choice of positive integral degrees on the arrows. Then
\[
 \delta(A)\leq\operatorname{rank}_{\mathbb Q}\Delta_C\leq \operatorname{rk}(\Gamma_C).
\]
If the distinguished paths are pairwise arrow-disjoint and each uses at least two distinct arrows, then $\delta(A)=\operatorname{rk}(\Gamma_C)$.
\end{thm}

\begin{proof}
Let $\lambda=(\lambda_a)_{a\in Q_1}\in(\Bbbk^\times)^{Q_1}$ and consider the automorphism $g_\lambda$ of $\Bbbk Q$ given by $g_\lambda(e_i)=e_i$ for all $i\in Q_0$ and $g_\lambda(a)=\lambda_a a$ for all $a\in Q_1$.
For each $j=1,\ldots,N$, we have $g_\lambda(q_j)=\lambda^{\nu(q_j)}q_j$, where $\lambda^u=\prod_{a\in Q_1}\lambda_a^{u_a}$. Note that $g_\lambda(I_{\rm mon})=I_{\rm mon}$. By \eqref{eq:degree-d-relations}, to check whether $g_\lambda(I)=I$, it suffices to check whether the row space of $C$ is preserved under the corresponding scaling of its columns.

Consider the reduced row echelon form of $C$. Let $v$ be a nonzero row with leading entry in column $i$. For $\mu=(\mu_1,\ldots,\mu_N)\in(\Bbbk^\times)^N$, we denote by $D_\mu$ the diagonal matrix with diagonal entries $\mu_j$. By comparing the pivot columns, we know that $vD_\mu$ belongs to the row space of $C$ if and only if $vD_\mu=\mu_i v$, that is,
\[
    \mu_i=\mu_j \quad\text{for all }j\in\operatorname{Supp}(v).
\]
Therefore, $D_\mu$ preserves the row space of $C$ if and only if $\mu_i=\mu_j$ whenever $i$ and $j$ belong to the same connected component of $\Gamma_C$. The group consisting of such diagonal matrices is a torus of codimension $\operatorname{rk}(\Gamma_C)$ in $(\Bbbk^\times)^N$. In particular, $\operatorname{rk}(\Gamma_C)$ is independent of the ordering of the columns of $C$.

Now take $\mu_j=\lambda^{\nu(q_j)}$ for $j=1,\ldots,N$. By the above discussion, $g_\lambda(I)=I$ if and only if
\begin{equation}\label{eq:character-equations}
    \lambda^{\nu(q_i)-\nu(q_j)}=1
    \quad\text{for every edge }\{i,j\}\text{ of }\Gamma_C.
\end{equation}
Denote by $T$ the reduced identity component of the subgroup of $(\Bbbk^\times)^{Q_1}$ defined by \eqref{eq:character-equations}. By the Smith normal form of $\Delta_C$, after a change of coordinates, the equations in \eqref{eq:character-equations} are of the form
\[
    t_i^{d_i}=1,\qquad i=1,\ldots,r,
\]
where $d_i>0$ and $r=\operatorname{rank}_{\mathbb Q}\Delta_C$. Thus $T$ is a torus of dimension $|Q_1|-r$. Since the classes of the arrows form a basis of $\rad A/(\rad A)^2$, the action of $T$ on $A$ is faithful. We can therefore regard $T$ as a torus of $\Aut^\circ_{\Bbbk Q_0}(A)$, and by the definition of $\delta(A)$, we have
\[
    \delta(A)\leq |Q_1|-\dim T
    =\operatorname{rank}_{\mathbb Q}\Delta_C.
\]

Let $F$ be a spanning forest of $\Gamma_C$. For each edge $\{i,j\}$ of $\Gamma_C$, let $i=i_0,i_1,\ldots,i_s=j$ be the unique path from $i$ to $j$
in $F$. Then
\[
    \nu(q_i)-\nu(q_j)
    =\sum_{k=0}^{s-1}
    \bigl(\nu(q_{i_k})-\nu(q_{i_{k+1}})\bigr).
\]
This shows that the rows of $\Delta_C$ corresponding to the edges in $F$ generate the row space of $\Delta_C$. In particular, $\operatorname{rank}_{\mathbb Q}\Delta_C\leq\operatorname{rk}(\Gamma_C)$. If the $q_j$ are pairwise arrow-disjoint, then the vectors $\nu(q_j)$ have disjoint nonempty supports and hence are linearly independent over $\mathbb Q$. By successively considering the leaves of $F$, one can check that the rows of $\Delta_C$ corresponding to the edges in $F$ are also linearly independent. In this case, we have $\operatorname{rank}_{\mathbb Q}\Delta_C=\operatorname{rk}(\Gamma_C)$.

Now suppose that the $q_j$ are pairwise arrow-disjoint and each $q_j$ contains at least two distinct arrows. We will show that $T$ is a maximal torus of $\Aut^\circ_{\Bbbk Q_0}(A)$. Let $S$ be a torus of $\Aut^\circ_{\Bbbk Q_0}(A)$ containing $T$. It suffices to show that $\Bbbk\bar a$ is $S$-stable for each $a\in Q_1$.

Fix an arrow $a\in Q_1$ and an integer $d>\max\{\ell(q_j)\mid j=1,\ldots,N\}$. We assign degree $1$ to $a$. For each $j=1,\ldots,N$, denote by $m_j$ the number of occurrences of $a$ in $q_j$. For each arrow $b\neq a$ appearing in $q_j$, we set
\[
    \deg b=\frac{d-m_j}{\ell(q_j)-m_j}.
\]
Note that $\ell(q_j)>m_j$ and hence $\deg b>1$. Since the $q_j$ are pairwise arrow-disjoint, the above assignment is well defined. We assign degree $2$ to all the remaining arrows. Then
\[
    \deg q_j=d\quad\text{for all }j=1,\ldots,N,
    \qquad
    \deg a<\deg b\quad\text{for all }b\in Q_1\setminus\{a\}.
\]
Multiplying all the degrees by a common denominator, we obtain a positive integral grading of $A$ with the above properties (where the common degree of the $q_j$ may change).

By \eqref{eq:character-equations}, the image of the morphism
\[
    \Bbbk^\times\longrightarrow(\Bbbk^\times)^{Q_1},
    \qquad c\longmapsto(c^{\deg b})_{b\in Q_1}
\]
is contained in $T$. Note that the homogeneous component of $A$ of degree $\deg a$ is precisely $\Bbbk\bar a$. Since $S$ is commutative and contains $T$, this homogeneous component is $S$-stable.

Thus, for each $s\in S$, we have $s(\bar a)=\lambda_a\bar a$ for all $a\in Q_1$, where the scalars $\lambda_a\in\Bbbk^\times$ satisfy \eqref{eq:character-equations}. By  the connectedness of $S$, we have $S\subseteq T$ and hence $S=T$. Thus $T$ is a maximal torus of
$\Aut^\circ_{\Bbbk Q_0}(A)$, and
$ \delta(A)=|Q_1|-\dim T
    =\operatorname{rank}_{\mathbb Q}\Delta_C
    =\operatorname{rk}(\Gamma_C)$.
\end{proof}

\begin{cor}\label{cor:derived-arrow-count}
Let $A$ and $B$ be algebras derived equivalent over $\Bbbk$. Suppose $A$ has a presentation as in Definition~\ref{setup:paths} in which the distinguished paths are pairwise arrow-disjoint and each uses at least two distinct arrows.
\begin{enumerate}
\item If $B$ also has such a presentation, then $|Q_1^A|-|Q_1^B|=\operatorname{rk}(\Gamma_{C_A})-\operatorname{rk}(\Gamma_{C_B})$.
\item If $B$ is semimonomial, then $|Q_1^A|-|Q_1^B|=\operatorname{rk}(\Gamma_{C_A})$.
\end{enumerate}
\end{cor}

\begin{proof}
Let $\overline{\Bbbk}$ be an algebraic closure of $\Bbbk$. As in the proof of \cite[Corollary~5.3]{XiZhang}, the algebras $A\otimes_{\Bbbk}\overline{\Bbbk}$ and $B\otimes_{\Bbbk}\overline{\Bbbk}$ are derived equivalent by \cite[Theorem~2.1]{Rickard91}. Note that the Gabriel quivers and the relation graphs are unchanged under the extension of scalars. Moreover, a semimonomial presentation remains semimonomial, since its defining ideal is homogeneous with respect to path content. Thus we may assume that $\Bbbk$ is algebraically closed.
By Theorem~\ref{thm:arrow-count}, we have $\delta(A)=\operatorname{rk}(\Gamma_{C_A})$.

(1) By the same theorem, we have $\delta(B)=\operatorname{rk}(\Gamma_{C_B})$. Then the conclusion follows from \eqref{eq:derived-difference}.

(2) Since $B$ is semimonomial, the independent scalings of the arrows in a semimonomial presentation of $B$ give a torus of dimension $|Q_1^B|$ fixing the vertex idempotents. By Lemma~\ref{lem:outer-rank}, we have $\delta(B)=0$. Therefore, by \eqref{eq:derived-difference},
$|Q_1^A|-|Q_1^B|=\delta(A)-\delta(B)=\operatorname{rk}(\Gamma_{C_A})$.
\end{proof}

\begin{eg}\label{eg:hu-xi-cycles}
Consider a derived equivalence between the algebras $A=\Bbbk Q^A/I_A$ and $B=\Bbbk Q^B/I_B$ in \cite[Example~4.10]{HX}. Their quivers are
\[
 Q^A=\begin{tikzcd}[column sep=2.5em]
 1 \arrow[r,bend left=18,"\alpha"] & 2 \arrow[l,bend left=18,"\delta"] \arrow[r,bend left=18,"\beta"] & 3 \arrow[l,bend left=18,"\gamma"]
 \end{tikzcd}
 \qquad
 Q^B=\begin{tikzcd}[column sep=2.2em,row sep=1.1em]
 1 \arrow[r,"\alpha'"] & 2 \arrow[dl,"\beta'"] \\
 3 \arrow[u,"\gamma'"] &
 \end{tikzcd}
\]
and
\[
 I_A=\langle\alpha\delta\alpha,\gamma\delta,\delta\alpha-\beta\gamma\rangle,
 \qquad I_B=\langle\alpha'\beta'\gamma'\alpha',\gamma'\alpha'\beta'\gamma'\rangle.
\]
The cycles $\delta\alpha$ and $\beta\gamma$ lie outside $\langle\alpha\delta\alpha,\gamma\delta\rangle$ and use four distinct arrows. The coefficient matrix $C_A=(1,-1)$ has rank one and two columns, so Theorem~\ref{thm:recognition} shows that $A$ is nonmonomial. Its graph has one edge. Since $B$ is monomial, Corollary~\ref{cor:derived-arrow-count}(2) gives $|Q_1^A|-|Q_1^B|=1$, as the two quivers show.
\end{eg}

\begin{rmk}
The condition on the number of distinct arrows in each path is needed in Theorem~\ref{thm:arrow-count}. Over an algebraically closed field of characteristic different from two, take
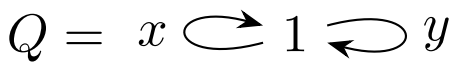
\[
 Q=\begin{tikzpicture}[baseline=(vertex.base),>=Stealth]
     \node (vertex) {$1$};
     \draw[->] (vertex) edge[loop left,min distance=7mm] node[left] {$x$} (vertex)
                        edge[loop right,min distance=7mm] node[right] {$y$} (vertex);
   \end{tikzpicture}
 \qquad A=\Bbbk Q/\langle xy,yx,x^2+y^2\rangle.
\]
Note that $C=(1,1)$ and $\operatorname{rk}(\Gamma_C)=1$. By Theorem~\ref{thm:recognition}, $A$ is not monomial. However, if we set $u=x+y$ and $v=x-y$, then we have \[A\cong\Bbbk[u,v]/\langle u^2,v^2\rangle.\]
In particular, $A$ is semimonomial. By the proof of Corollary~\ref{cor:derived-arrow-count}(2), we have $\delta(A)=0$.
\end{rmk}

\subsection{Arrow counts for skew-gentle algebras}
\label{subsec:skew-arrow-counts}

In this subsection, we study the numbers of arrows of skew-gentle algebras under derived equivalences.

Let $(Q,Z,\mathrm{Sp})$ be a skew-gentle triple and $A$ the corresponding skew-gentle algebra. As before, we denote by $Q^{\mathrm{sp}}$ the quiver obtained from $Q$ by adding the special loops, and by $Q^{\mathrm{sg}}=Q^A$ the Gabriel quiver of $A$.

We call a special vertex $v$ \defn{internal} if there is both an incoming and an outgoing arrow at $v$ in $Q$. Denote by $S$ the set of internal special vertices in $Q$ and let
\[
    E:=\{a\in Q_1\mid s(a),t(a)\in\mathrm{Sp},
                  \ \{s(a),t(a)\}\cap S\neq\varnothing\}.
\]
Note that by Corollary~\ref{cor:skew-monomial}, $A$ is monomial if and only if $S=\varnothing$. Let $C$ be the coefficient matrix of the binomial relations in \eqref{eq:split-binomial}.

\begin{thm}\label{thm:skew-arrow-count}
With the notations as above, we have
\[
    \operatorname{rank}_{\mathbb Q}\Delta_C=|S|+|E|.
\]
Moreover, if $\Bbbk$ is algebraically closed, then $\delta(A)=\operatorname{rank}_{\mathbb Q}\Delta_C$.

In particular, let $A$ and $B$ be two derived equivalent skew-gentle algebras over an arbitrary field $\Bbbk$, with the corresponding coefficient matrices $C_A$ and $C_B$, respectively. Then
\[
    |Q_1^A|-|Q_1^B|
    =\operatorname{rank}_{\mathbb Q}\Delta_{C_A}
    -\operatorname{rank}_{\mathbb Q}\Delta_{C_B}.
\]
\end{thm}

\begin{proof}
By the construction of the split binomial relations in \eqref{eq:split-binomial}, each distinguished path appears in exactly one binomial relation. Thus $\Gamma_C$ consists of disjoint edges, each corresponding to a binomial relation.

We first compute the rank of $\Delta_C$ over $\mathbb Q$. For convenience, for each vertex $i\in Q_0$, we write
\[
    i^0=
    \begin{cases}
        i^-, & i\in\mathrm{Sp},\\
        i,   & i\notin\mathrm{Sp}.
    \end{cases}
\]
For each ordinary arrow $d\colon i\to j$ and each pair of lifts $x$ of $i$ and $y$ of $j$, denote by $u^d_{x,y}:=\nu(d_{x,y})$ the content vector of $d_{x,y}$ in $\mathbb Q^{Q_1^A}$.

We associate the following vectors to the arrow $d$:
\begin{itemize}
    \item $c_d:=u^d_{i^0,j^0}$;
    \item if $i\in\mathrm{Sp}$, set $s_d:=u^d_{i^+,j^0}-u^d_{i^-,j^0}$;
    \item if $j\in\mathrm{Sp}$, set $t_d:=u^d_{i^0,j^+}-u^d_{i^0,j^-}$;
    \item if $i,j\in\mathrm{Sp}$, set $w_d:=u^d_{i^+,j^+}-u^d_{i^+,j^-}-u^d_{i^-,j^+}+u^d_{i^-,j^-}$.
\end{itemize}
It is easy to check that all the vectors defined above, for $d\in Q_1$, form a basis of $\mathbb Q^{Q_1^A}$.

Now consider an internal special vertex $v\in S$ with the unique incoming arrow $a\colon i\to v$ and the unique outgoing arrow $b\colon v\to j$.
By \eqref{eq:split-binomial}, the corresponding rows of $\Delta_C$ are, up to signs, given by
\[
    r^v_{x,y}
    :=u^a_{x,v^+}-u^a_{x,v^-}
      +u^b_{v^+,y}-u^b_{v^-,y}
\]
for all lifts $x$ of $i$ and $y$ of $j$.

Note that $r^v_{i^0,j^0}=t_a+s_b$. Moreover, we have $r^v_{i^+,y}-r^v_{i^-,y}=w_a$ if $i\in\mathrm{Sp}$, and $r^v_{x,j^+}-r^v_{x,j^-}=w_b$ if $j\in\mathrm{Sp}$.
Therefore, the row space of $\Delta_C$ is generated by the following two types of vectors:
\begin{itemize}
    \item $t_a+s_b$ for each $v\in S$, where $a$ and $b$ are the incoming and outgoing ordinary arrows at $v$, respectively;
    \item $w_d$ for each $d\in E$.
\end{itemize}
Note that each $t_a$ (respectively, $s_b$) appears in at most one vector of the first type. By the basis of $\mathbb Q^{Q_1^A}$ constructed above, the vectors of these two types are linearly independent. Thus they form a basis of the row space of $\Delta_C$, and we have $\operatorname{rank}_{\mathbb Q}\Delta_C=|S|+|E|$.

Now suppose that $\Bbbk$ is algebraically closed. We will show that $\delta(A)=\operatorname{rank}_{\mathbb Q}\Delta_C$. Since all the distinguished paths are of length two, by Theorem~\ref{thm:arrow-count}, it suffices to show that
$\delta(A)\geq\operatorname{rank}_{\mathbb Q}\Delta_C$.

Let $T$ be a maximal torus of $\Aut^\circ_{\Bbbk Q_0^A}(A)$. Note that each arrow appearing in a binomial relation has an endpoint over an internal special vertex. By the uniqueness of the incoming and outgoing ordinary arrows at this vertex, such an arrow has no parallel arrow in $Q^A$. Thus, for each such arrow $\alpha$ and each $g\in T$, we have
\[
    g(\bar\alpha)\equiv\lambda_\alpha(g)\bar\alpha
    \pmod{(\rad A)^2}
\]
with $\lambda_\alpha(g)\in\Bbbk^\times$.

For an internal special vertex $v$, consider the two paths $p^+=a_{x,v^+}b_{v^+,y}$, and $p^-=a_{x,v^-}b_{v^-,y}$. By the construction of the quadratic defining relations of $A$, we have $\overline{p^+}=\overline{p^-}\notin(\rad A)^3$. Applying $g\in T$ to this equality and considering the images in $(\rad A)^2/(\rad A)^3$, we obtain
\[
    \lambda_{a_{x,v^+}}(g)\lambda_{b_{v^+,y}}(g)
    =
    \lambda_{a_{x,v^-}}(g)\lambda_{b_{v^-,y}}(g).
\]

For each arrow space in $\rad A/(\rad A)^2$, we choose a basis consisting of common eigenvectors of $T$. For the arrows appearing in the binomial relations, we just take their classes as above.
By the proof of Lemma~\ref{lem:outer-rank}, the action of $T$ on $\rad A/(\rad A)^2$ is faithful. Moreover, by the above discussion, with respect to the chosen basis, the image of $T$ in $(\Bbbk^\times)^{Q_1^A}$ satisfies
\eqref{eq:character-equations}.
Thus, by the proof of Theorem~\ref{thm:arrow-count},
\[
    \dim T\leq |Q_1^A|-
    \operatorname{rank}_{\mathbb Q}\Delta_C.
\]
Therefore,
\[
    \delta(A)=|Q_1^A|-\dim T
    \geq\operatorname{rank}_{\mathbb Q}\Delta_C,
\]
as required.

The last statement follows from \eqref{eq:derived-difference} when $\Bbbk$ is algebraically closed. For an arbitrary field $\Bbbk$, as in the proof of Corollary~\ref{cor:derived-arrow-count}, we pass to its algebraic closure $\overline{\Bbbk}$. Since the split presentations, and hence the matrices $\Delta_{C_A}$ and $\Delta_{C_B}$, are unchanged under the extension of scalars, we obtain the same equality.
\end{proof}

\begin{eg}
\begin{enumerate}
\item Let $2$ and $3$ be the special vertices in the chain
\[
  \begin{tikzcd}[column sep=large]
    1\arrow[r,"a"] & 2\arrow[r,"b"] & 3\arrow[r,"c"] & 4
  \end{tikzcd}
  \qquad ab=bc=0.
\]
Each of the relations $ab=0$ and $bc=0$ gives two binomials in the split presentation. Thus $\Gamma_C$ consists of four disjoint edges and $\operatorname{rk}(\Gamma_C)=4$. By Theorem~\ref{thm:skew-arrow-count}, $\operatorname{rank}_{\mathbb Q}\Delta_C=2+1=3$.

\item Suppose that two skew-gentle algebras are derived equivalent and that, in each triple, every special vertex is internal and no ordinary arrow joins two special vertices. By Theorem~\ref{thm:skew-arrow-count}, the difference in the numbers of Gabriel arrows then equals the difference in the numbers of special vertices.

In Example~\ref{eg:a3-special-loop}, the hereditary algebra of type $D_4$ and the commutative diamond each have one special vertex in their skew-gentle presentations. The two algebras are derived equivalent by Lemma~\ref{lem:bb-branches} applied at the trivalent vertex of $D_4$ with $n=2$ (a change of sign on one arrow gives the commutativity relation). Only the diamond has an internal special vertex, and its Gabriel quiver has four arrows while that of $D_4$ has three.
\end{enumerate}
\end{eg}

\begin{cor}\label{cor:skew-separate-counts}
Let $A$ and $B$ be skew-gentle algebras that are derived equivalent. If the ordinary quiver of each triple has at least three vertices, then the two triples have the same number of ordinary arrows and the same number of special loops.
\end{cor}

\begin{proof}
As in the proof of Corollary~\ref{cor:derived-arrow-count}, we may assume that $\Bbbk$ is algebraically closed.
First suppose that one of the two triples has no special vertices. By \cite[Corollary~1.2]{SZ03}, both $A$ and $B$ are gentle.  Thus both triples have no special vertices, and the conclusion follows from Theorem~\ref{thm:skew-arrow-count}.

Now suppose that both triples have special vertices. Let $(Q,Z,\mathrm{Sp})$ be the triple defining $A$. As in the proof of Theorem~\ref{thm:skew-arrow-count}, denote by $S$ the set of internal special vertices and by $E$ the set of ordinary arrows between two special vertices with at least one endpoint in $S$.
Since $Q$ is connected and $|Q_0|\geq 3$, each ordinary arrow between two special vertices belongs to $E$. Note that an ordinary arrow with zero, one or two special endpoints gives one, two or four arrows in $Q^A$, respectively. By counting the arrows in $Q^A$, we have
$|Q_1^A|=|Q_1|+|\mathrm{Sp}|+|S|+|E|$.
Therefore, by Theorem~\ref{thm:skew-arrow-count},
\[
\begin{aligned}
    |Q_1^A|-\operatorname{rank}_{\mathbb Q}\Delta_{C_A}
    &=|Q_1|+|\mathrm{Sp}|+|S|+|E|-|S|-|E|\\
    &=|Q_1|+|\mathrm{Sp}|\\
    &=|Q_1^{\mathrm{sp}}|.
\end{aligned}
\]
By the last statement of Theorem~\ref{thm:skew-arrow-count}, the number $|Q_1^{\mathrm{sp}}|$ is the same for the two triples defining $A$ and $B$.

Let $K_A=(\dim_{\Bbbk}e_iAe_j)_{i,j\in Q_0^A}$ be the Cartan matrix of $A$.
Since a derived equivalence preserves the Euler form on $K_0(\per A)$, the matrices $K_A+K_A^{\mathsf T}$ and $K_B+K_B^{\mathsf T}$ are congruent over $\ZZ$. In particular, they have the same rank over $\mathbb Q$. Since $|Q_0^A|=|Q_0|+|\mathrm{Sp}|$ and $|Q_1^{\mathrm{sp}}|$ are preserved under derived equivalence, it suffices to show that
\[
\begin{aligned}
    \operatorname{rank}_{\mathbb Q}(K_A+K_A^{\mathsf T})
    &=2|Q_0|-|Q_1|\\
    &=2|Q_0^A|-|Q_1^{\mathrm{sp}}|-|\mathrm{Sp}|.
\end{aligned}
\]

We first consider the gentle pair $(Q^{\mathrm{sp}},Z\cup\{\varepsilon_v^2\mid v\in\mathrm{Sp}\}).$ Let $\mathcal P'$ be the set of maximal paths of positive length which do not contain any of the above relations as a subpath. By the gentle conditions, each arrow of $Q^{\mathrm{sp}}$ appears exactly once and each vertex appears at most twice in the paths in $\mathcal P'$ (counted with multiplicity). For each vertex $i$ appearing only once, we add the trivial path $e_i$ to $\mathcal P'$.
Thus each vertex of $Q^{\mathrm{sp}}$ appears exactly twice, and we have
\[
    \sum_{p\in\mathcal P'}(\ell(p)+1)=2|Q_0|,
    \qquad
    \sum_{p\in\mathcal P'}\ell(p)=|Q_1^{\mathrm{sp}}|.
\]
Therefore, $|\mathcal P'|=2|Q_0|-|Q_1^{\mathrm{sp}}|$.

For each path in $\mathcal P'$, we delete all the special loops and denote the set of the resulting paths in $Q$ by $\mathcal P$. Note that each ordinary arrow appears exactly once in the paths in $\mathcal P$, and
$|\mathcal P|=|\mathcal P'|$. Moreover, we have the following two cases:
\begin{itemize}
    \item Each ordinary vertex appears exactly twice in the paths in $\mathcal P$.
    \item Each special vertex appears exactly once in the paths in $\mathcal P$.
\end{itemize}
Indeed, for each special vertex $v$, its ordinary incoming and outgoing arrows, whenever they exist, belong to the maximal path containing $\varepsilon_v$.

For each $p\in\mathcal P$ and $i\in Q_0$, denote by $m_p(i)$ the number of occurrences of $i$ in $p$. We now associate two types of vectors in $\mathbb Q^{Q_0^A}$ to the paths in $\mathcal P$ and the vertices in $\mathrm{Sp}$, respectively:
\begin{itemize}
    \item For each $p\in\mathcal P$, define a vector $d_p$ by $ (d_p)_i=m_p(i)$ for each $i\notin\mathrm{Sp}$, and $(d_p)_{v^+}=(d_p)_{v^-}=m_p(v)$, for each $v\in\mathrm{Sp}$.

    \item For each $v\in\mathrm{Sp}$, define a vector
    $f_v$ by
    \[
        (f_v)_i=
        \begin{cases}
            1, & i=v^+,\\
            -1, & i=v^-,\\
            0, & \text{otherwise}.
        \end{cases}
    \]
\end{itemize}
Denote by $D$ the matrix whose rows are the vectors $d_p$ with $p\in\mathcal P$ and $f_v$ with $v\in\mathrm{Sp}$.

We will show that
\[
    K_A+K_A^{\mathsf T}
    =D^{\mathsf T}D
    =\sum_{p\in\mathcal P}d_p^{\mathsf T}d_p
     +\sum_{v\in\mathrm{Sp}}f_v^{\mathsf T}f_v.
\]
By the construction of the split presentation, the nonzero paths in $Q^A$ of positive length are precisely the lifts of the subpaths of positive length of the paths in $\mathcal P$. For each such subpath in $Q$, after fixing the lifts of its starting and ending vertices, all choices of the lifts of its intermediate special vertices give the same nonzero element in $A$.
Moreover, the elements obtained from distinct subpaths or distinct choices of endpoint lifts are linearly independent, since the binomial relations only identify lifts of the same ordinary path.

Thus, in the sum $\sum_{p\in\mathcal P}d_p^{\mathsf T}d_p$, the contributions from pairs of distinct vertex occurrences on each path give precisely the contributions of the paths of positive length to $K_A+K_A^{\mathsf T}$. It remains to consider the contributions from a single vertex occurrence:
\begin{itemize}
    \item For each ordinary vertex $i$, since it appears twice in the paths in $\mathcal P$, its contribution to the $(i,i)$-entry is $2$.

    \item For each special vertex $v$, the contribution to the submatrix indexed by $v^+,v^-$ is
    \[
        \begin{pmatrix}
            1&1\\
            1&1
        \end{pmatrix}
        +
        \begin{pmatrix}
            1&-1\\
            -1&1
        \end{pmatrix}
        =
        \begin{pmatrix}
            2&0\\
            0&2
        \end{pmatrix},
    \]
    where the second summand is given by $f_v^{\mathsf T}f_v$.
\end{itemize}
These are precisely the contributions of the trivial paths in $Q^A$. Therefore, $K_A+K_A^{\mathsf T}=D^{\mathsf T}D$.

Finally, we show that the rows of $D$ are linearly independent over $\mathbb Q$. Suppose that
\[
    \sum_{p\in\mathcal P}c_p d_p
    +\sum_{v\in\mathrm{Sp}}b_v f_v=0,
    \qquad c_p,b_v\in\mathbb Q.
\]
For each special vertex $v$, denote by $p_v$ the unique path in $\mathcal P$ containing $v$. By considering the two coordinates corresponding to $v^+$ and $v^-$, we have $c_{p_v}+b_v=0$ and $c_{p_v}-b_v=0$. Thus $c_{p_v}=b_v=0$.

For each ordinary vertex $i$, denote by $p_i$ and $p_i'$ the two paths in $\mathcal P$ containing the two occurrences of $i$ (possibly $p_i=p_i'$). By considering the coordinate corresponding to $i$, We have $c_{p_i}+c_{p_i'}=0$. Since $\mathrm{Sp}\neq\varnothing$, there is at least one path $p$ with $c_p=0$. Moreover, since $Q$ is connected and each ordinary arrow belongs to exactly one path in $\mathcal P$, by the above equalities we obtain $c_p=0$ for all $p\in\mathcal P$.
Therefore, the rows of $D$ are linearly independent over $\mathbb Q$, and we have
\[
\begin{aligned}
    \operatorname{rank}_{\mathbb Q}(K_A+K_A^{\mathsf T})
    &=\operatorname{rank}_{\mathbb Q}(D^{\mathsf T}D)\\
    &=\operatorname{rank}_{\mathbb Q}D\\
    &=|\mathcal P|+|\mathrm{Sp}|\\
    &=2|Q_0|-|Q_1^{\mathrm{sp}}|+|\mathrm{Sp}|\\
    &=2|Q_0|-|Q_1|,
\end{aligned}
\]
as required.
\end{proof}

\begin{rmk}
The special loops in a skew-gentle presentation correspond bijectively to the orbifold points of order two in its geometric model \cite[Section~3]{LSV}. Thus, under the hypotheses of Corollary~\ref{cor:skew-separate-counts}, the orbifolds associated to the two triples have the same number of orbifold points. For the corresponding Fukaya category models, see \cite[Section~8.4]{BSW} and \cite[Section~5]{AP}.
\end{rmk}

\subsection{Arbitrary differences in arrow counts}\label{subsec:realization}

For each integer $d$, we construct two derived equivalent algebras $A$ and $B$ such that $|Q_1^A|-|Q_1^B|=d$. Each algebra is defined by a single quadratic relation.

\begin{lem}\label{lem:bb-branches}
Let $Q_w$ be a finite oriented tree with a chosen vertex $w$, and let $v,i_1,\ldots,i_n$ be distinct new vertices, where $n\geq2$. Let $Q$ and $Q'$ be the quivers shown below. In each diagram the box denotes $Q_w$, and the arrows entering the box end at $w$.
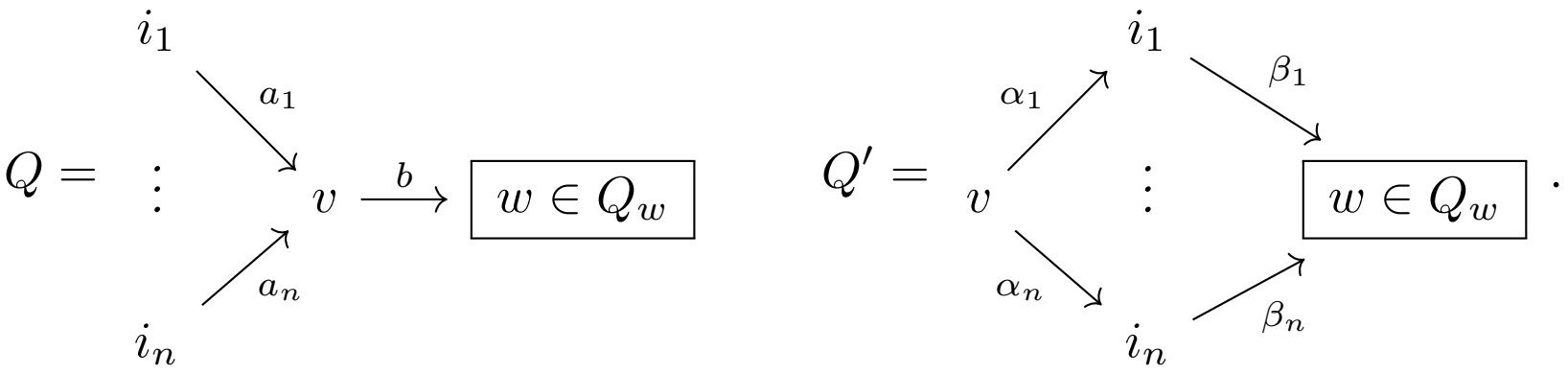
\[
Q=\begin{tikzcd}[row sep=0.9em,column sep=1.7em]
  i_1\arrow[dr,"a_1"] && \\
  \vdots & v\arrow[r,"b"] & \boxed{\,w\in Q_w\,} \\
  i_n\arrow[ur,"a_n"'] &&
\end{tikzcd}
\qquad
Q'=\begin{tikzcd}[row sep=0.9em,column sep=1.7em]
  & i_1\arrow[dr,"\beta_1"] & \\
  v\arrow[ur,"\alpha_1"]\arrow[dr,"\alpha_n"'] & \vdots & \boxed{\,w\in Q_w\,} \\
  & i_n\arrow[ur,"\beta_n"'] &
\end{tikzcd}.
\]
Then $H=\Bbbk Q$ is derived equivalent to $\Bbbk Q'/\bigl\langle\sum_{h=1}^n\alpha_h\beta_h\bigr\rangle$.
\end{lem}

\begin{proof}
Let $X$ be the cokernel in the exact sequence
\[
  0\longrightarrow P_v
  \xrightarrow{f}\bigoplus_{h=1}^n P_{i_h}
  \xrightarrow{\pi}X\longrightarrow 0,
  \qquad f(p)=(a_1p,\ldots,a_np).
\]
Since the arrows $a_1,\ldots,a_n$ enter $v$, the simple module $S_v$ is not injective. The Brenner--Butler construction for a hereditary algebra therefore gives the tilting module $T=X\oplus\bigoplus_{i\ne v}P_i$ (see for example in \cite[Section~3.1]{AGM02}). Hence $H$ is derived equivalent to $\End_H(T)$.

By the description of $\End_H(T)$ in \cite[Section~3.1]{AGM02}, its quiver is $Q'$. The arrow $\alpha_h\colon v\to i_h$ represents the restriction of $\pi$ to $P_{i_h}$, and $\beta_h\colon i_h\to w$ represents the map $P_w\to P_{i_h}$ given by left multiplication by $a_hb$. The minimal defining relations in this presentation are indexed by the arrows leaving $v$ in $Q$. The only such arrow is $b$, and its relation is the sum of the paths $\alpha_h\beta_h$. Indeed, for $p\in P_w$, the sum of the corresponding maps sends $p$ to
\[
  \pi\bigl((a_hbp)_{h=1}^n\bigr)=\pi f(bp)=0.
\]
Thus $\End_H(T)\cong\Bbbk Q'/\bigl\langle\sum_{h=1}^n\alpha_h\beta_h\bigr\rangle$.
\end{proof}

\begin{cor}\label{cor:arbitrary-arrow-difference}
For every integer $d$ there exist connected, derived equivalent finite-dimensional $\Bbbk$-algebras $A$ and $B$, each nonmonomial and defined by a single minimal quadratic relation, such that
\[
   |Q_1^A|-|Q_1^B|=d.
\]
\end{cor}

\begin{proof}
We choose $n,m\ge2$ with $n-m=d$. Let $H$ be the path algebra of the tree
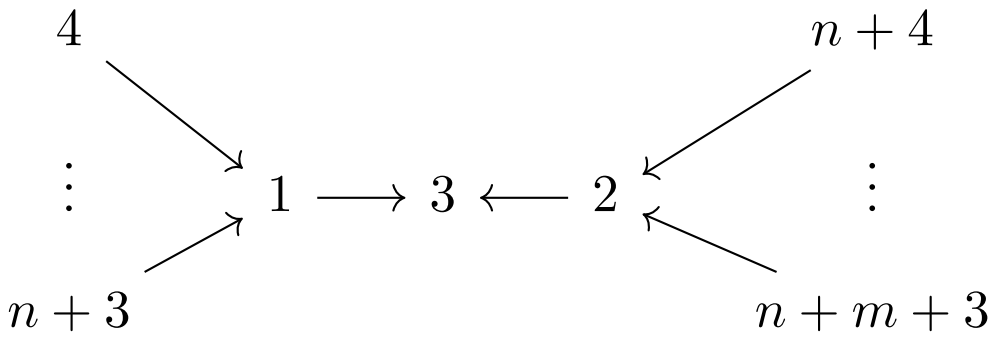
\[
\begin{tikzcd}[row sep=0.8em,column sep=1.7em]
  4\arrow[dr] &&&& n+4\arrow[dl] \\
  \vdots & 1\arrow[r] & 3 & 2\arrow[l] & \vdots \\
  n+3\arrow[ur] &&&& n+m+3\arrow[ul]
\end{tikzcd}
\]
with $n$ leaves on the left and $m$ on the right. By Lemma~\ref{lem:bb-branches}, tilting $H$ at vertex $1$ gives $A$, and tilting $H$ at vertex $2$ gives $B$. Thus both algebras are derived equivalent to $H$. Their Gabriel quivers are
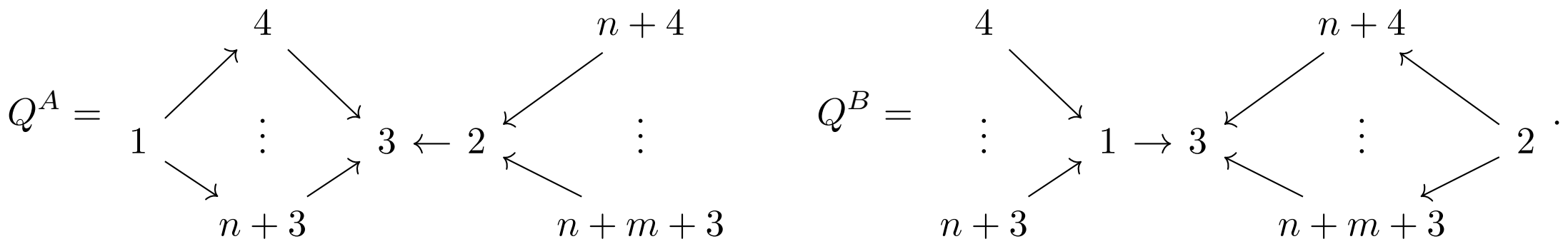
\[
Q^A=\begin{tikzcd}[row sep=0.8em,column sep=1em]
  & 4\arrow[dr] &&& n+4\arrow[dl] \\
  1\arrow[ur]\arrow[dr] & \vdots & 3 & 2\arrow[l] & \vdots \\
  & n+3\arrow[ur] &&& n+m+3\arrow[ul]
\end{tikzcd}
\qquad
Q^B=\begin{tikzcd}[row sep=0.8em,column sep=1em]
  4\arrow[dr] &&& n+4\arrow[dl] & \\
  \vdots & 1\arrow[r] & 3 & \vdots & 2\arrow[ul]\arrow[dl] \\
  n+3\arrow[ur] &&& n+m+3\arrow[ul] &
\end{tikzcd}.
\]
The defining relation of $A$ is the sum of the $n$ paths $1\to i\to3$ for $4\le i\le n+3$, and that of $B$ is the sum of the $m$ paths $2\to j\to3$ for $n+4\le j\le n+m+3$. Both quivers are connected. In each relation the paths are pairwise arrow-disjoint, and the coefficient matrix has rank one and at least two columns. Hence both algebras are nonmonomial by Theorem~\ref{thm:recognition}.

The two relation graphs are trees on $n$ and $m$ vertices, respectively. Corollary~\ref{cor:derived-arrow-count}(1) now gives
\[
 |Q_1^A|-|Q_1^B|
 =\operatorname{rk}(\Gamma_{C_A})-\operatorname{rk}(\Gamma_{C_B})
 =(n-1)-(m-1)=d. \qedhere
\]
\end{proof}

\begin{rmk}
For the pair $A,B$ constructed in Corollary~\ref{cor:arbitrary-arrow-difference}, we add $3\to1$ to $Q^A$ and $3\to2$ to $Q^B$, in each case opposite to the unique defining relation. For the resulting quivers $\widetilde Q^A$ and $\widetilde Q^B$, the mutation rule \cite[Definition~4.2]{FZ} gives
\[
   \widetilde Q^A \xleftarrow{\mu_1} Q^H \xrightarrow{\mu_2} \widetilde Q^B .
\]
If $d\ne0$, the Gabriel quivers $Q^A$ and $Q^B$ themselves lie in distinct mutation classes. Indeed, two mutation-equivalent acyclic quivers can be joined by mutations at sources and sinks \cite[Corollary~4]{CK06}, which preserve the number of arrows.
\end{rmk}

\bibliographystyle{alpha}
\bibliography{reference}

@article{AP,
  author  = {Amiot, Claire and Plamondon, Pierre-Guy},
  title   = {Skew-group {$A_\infty$}-categories as {Fukaya} categories of orbifolds},
  journal = {Adv. Math.},
  volume  = {500},
  pages   = {111064},
  year    = {2026},
  doi     = {10.1016/j.aim.2026.111064}
}

@article{AGM02,
  author  = {Aquino, R. M. and Green, E. L. and Marcos, E. N.},
  title   = {{Koszul} and quasi-{Koszul} algebras obtained by tilting},
  journal = {Colloq. Math.},
  volume  = {92},
  number  = {2},
  pages   = {197--224},
  year    = {2002},
  doi     = {10.4064/cm92-2-5}
}

@article{ALS,
  author  = {Artenstein, Dalia and Lanzilotta, Marcelo and Solotar, Andrea},
  title   = {Gerstenhaber structure on {H}ochschild cohomology of toupie algebras},
  journal = {Algebr. Represent. Theory},
  volume  = {23},
  number  = {2},
  pages   = {421--456},
  year    = {2020},
  doi     = {10.1007/s10468-019-09854-y}
}

@article{AS87,
  author  = {Assem, I. and Skowro{\'n}ski, A.},
  title   = {Iterated tilted algebras of type {$\widetilde{\mathbb{A}}_n$}},
  journal = {Math. Z.},
  volume  = {195},
  pages   = {269--290},
  year    = {1987},
  doi     = {10.1007/BF01166463}
}

@misc{BSW,
  author = {Barmeier, Severin and Schroll, Sibylle and Wang, Zhengfang},
  title  = {Partially wrapped {Fukaya} categories of orbifold surfaces},
  year   = {2024},
  note   = {\href{https://arxiv.org/abs/2407.16358}{arXiv:2407.16358}}
}

@article{BTCB,
  author  = {Bennett-Tennenhaus, Raphael and Crawley-Boevey, William},
  title   = {Semilinear clannish algebras},
  journal = {Proc. Lond. Math. Soc. (3)},
  volume  = {129},
  pages   = {e12637},
  year    = {2024},
  doi     = {10.1112/plms.12637}
}

@article{BH07,
  author  = {Bessenrodt, C. and Holm, T.},
  title   = {{$q$-Cartan} matrices and combinatorial invariants of derived categories for skewed-gentle algebras},
  journal = {Pacific J. Math.},
  volume  = {229},
  number  = {1},
  pages   = {25--47},
  year    = {2007},
  doi     = {10.2140/pjm.2007.229.25}
}

@article{Bongartz83,
  author  = {Bongartz, Klaus},
  title   = {Algebras and quadratic forms},
  journal = {J. London Math. Soc. (2)},
  volume  = {28},
  number  = {3},
  pages   = {461--469},
  year    = {1983},
  doi     = {10.1112/jlms/s2-28.3.461}
}

@article{BDR,
  author  = {Briggs, Benjamin and {Rubio y Degrassi}, Lleonard},
  title   = {Maximal tori in {$\mathrm{HH}^1$} and the fundamental group},
  journal = {Int. Math. Res. Not. IMRN},
  volume  = {2023},
  number  = {7},
  pages   = {5538--5568},
  year    = {2023},
  doi     = {10.1093/imrn/rnac026}
}

@article{CK06,
  author  = {Caldero, Philippe and Keller, Bernhard},
  title   = {From triangulated categories to cluster algebras {II}},
  journal = {Ann. Sci. \'{E}cole Norm. Sup. (4)},
  volume  = {39},
  number  = {6},
  pages   = {983--1009},
  year    = {2006},
  doi     = {10.1016/j.ansens.2006.09.003}
}

@misc{CX-almost-gentle,
  author       = {Chen, Pengyun and Xing, Bohan},
  title        = {A characterisation of almost gentle algebras},
  year         = {2026},
  howpublished = {arXiv:2611.20135 [math.RT]},
  url          = {https://arxiv.org/abs/2611.20135}
}

@article{CBClans,
  author  = {Crawley-Boevey, W. W.},
  title   = {Functorial filtrations {II}: clans and the {G}elfand problem},
  journal = {J. London Math. Soc. (2)},
  volume  = {40},
  number  = {1},
  pages   = {9--30},
  year    = {1989},
  doi     = {10.1112/jlms/s2-40.1.9}
}

@article{GP99,
  author  = {Gei{\ss}, C. and de la Pe{\~n}a, J. A.},
  title   = {Auslander--Reiten components for clans},
  journal = {Bol. Soc. Mat. Mexicana (3)},
  volume  = {5},
  number  = {2},
  pages   = {307--326},
  year    = {1999}
}

@article{FZ,
  author  = {Fomin, Sergey and Zelevinsky, Andrei},
  title   = {Cluster algebras {I}: foundations},
  journal = {J. Amer. Math. Soc.},
  volume  = {15},
  number  = {2},
  pages   = {497--529},
  year    = {2002}
}

@article{GAS,
  author  = {Guil-Asensio, Francisco and Saor{\'i}n, Manuel},
  title   = {The automorphism group and the {P}icard group of a monomial algebra},
  journal = {Comm. Algebra},
  volume  = {27},
  number  = {2},
  pages   = {857--887},
  year    = {1999},
  doi     = {10.1080/00927879908826466}
}

@article{HX,
  author  = {Hu, Wei and Xi, Changchang},
  title   = {Derived equivalences constructed by {M}ilnor patching},
  journal = {J. Noncommut. Geom.},
  volume  = {19},
  number  = {3},
  pages   = {1103--1137},
  year    = {2025},
  doi     = {10.4171/JNCG/611}
}

@article{HZ91,
  author  = {Huisgen-Zimmermann, Birge},
  title   = {Predicting syzygies over monomial relations algebras},
  journal = {Manuscripta Math.},
  volume  = {70},
  pages   = {157--182},
  year    = {1991},
  doi     = {10.1007/BF02568368}
}

@article{HZS,
  author  = {Huisgen-Zimmermann, Birge and Saor{\'i}n, Manuel},
  title   = {Geometry of chain complexes and outer automorphisms under derived equivalence},
  journal = {Trans. Amer. Math. Soc.},
  volume  = {353},
  number  = {12},
  pages   = {4757--4777},
  year    = {2001},
  doi     = {10.1090/S0002-9947-01-02815-X}
}

@article{LSV,
  author  = {Labardini-Fragoso, Daniel and Schroll, Sibylle and Valdivieso, Yadira},
  title   = {Derived categories of skew-gentle algebras and orbifolds},
  journal = {Glasg. Math. J.},
  volume  = {64},
  number  = {3},
  pages   = {649--674},
  year    = {2022},
  doi     = {10.1017/S0017089521000422}
}

@book{Milne,
  author    = {Milne, J. S.},
  title     = {Algebraic Groups: The Theory of Group Schemes of Finite Type over a Field},
  series    = {Cambridge Studies in Advanced Mathematics},
  publisher = {Cambridge University Press},
  volume    = {170},
  year      = {2017}
}

@article{Rickard91,
  author  = {Rickard, Jeremy},
  title   = {Derived equivalences as derived functors},
  journal = {J. London Math. Soc. (2)},
  volume  = {43},
  number  = {1},
  pages   = {37--48},
  year    = {1991},
  doi     = {10.1112/jlms/s2-43.1.37}
}

@article{SZ03,
  author  = {Schr{\"o}er, Jan and Zimmermann, Alexander},
  title   = {Stable endomorphism algebras of modules over special biserial algebras},
  journal = {Math. Z.},
  volume  = {244},
  number  = {3},
  pages   = {515--530},
  year    = {2003},
  doi     = {10.1007/s00209-003-0492-4}
}

@phdthesis{Hansper22,
  author = {Hansper, Ulrike},
  title  = {Classification of the indecomposable finite dimensional modules of clannish algebras},
  school = {Universit{\"a}t Bielefeld},
  year   = {2022},
  doi    = {10.4119/unibi/2962952}
}

@incollection{Ringel90,
  author    = {Ringel, Claus Michael},
  title     = {The canonical algebras},
  booktitle = {Topics in Algebra, Part 1 (Warsaw, 1988)},
  series    = {Banach Center Publications},
  volume    = {26},
  pages     = {407--432},
  year      = {1990},
  doi       = {10.4064/-26-1-407-432}
}

@book{Happel88,
  author    = {Happel, Dieter},
  title     = {Triangulated Categories in the Representation Theory of Finite Dimensional Algebras},
  series    = {London Mathematical Society Lecture Note Series},
  volume    = {119},
  publisher = {Cambridge University Press},
  year      = {1988},
  doi       = {10.1017/CBO9780511629228}
}

@article{XiZhang,
  author  = {Xi, Changchang and Zhang, Jin},
  title   = {Self-injective algebras under derived equivalences},
  journal = {J. Pure Appl. Algebra},
  volume  = {229},
  number  = {1},
  pages   = {107795},
  year    = {2025},
  doi     = {10.1016/j.jpaa.2024.107795}
}
\Addresses
\end{document}